\documentclass[11pt]{amsart}
\usepackage[T1]{fontenc}
\usepackage{lmodern}
\usepackage{amsmath,amssymb,amsthm,mathtools,array,mathrsfs}
\usepackage{microtype,etoolbox,needspace}
\usepackage[a4paper,hmargin=27mm,top=26mm,bottom=25mm]{geometry}
\makeatletter
\patchcmd{\section}{\scshape\centering}{\large\bfseries\raggedright}{}{\PackageError{flags}{Cannot adjust section headings}{}}
\patchcmd{\@settitle}{\uppercasenonmath\@title}{}{}{\PackageError{flags}{Cannot adjust article title}{}}
\patchcmd{\maketitle}{\uppercasenonmath\shorttitle}{}{}{\PackageError{flags}{Cannot adjust running title}{}}
\patchcmd{\@settitle}{\bfseries}{\Large\bfseries}{}{}
\patchcmd{\@setauthors}{\centering\footnotesize}{\centering\normalsize}{}{}
\patchcmd{\@setauthors}{\MakeUppercase{\authors}}{\authors}{}{}
\patchcmd{\maketitle}{\@nx\MakeUppercase{\the\toks@}}{\the\toks@}{}{}
\makeatother
\usepackage[hidelinks]{hyperref}
\newtheorem{theorem}{Theorem}[section]
\newtheorem*{introthm}{Main Theorem}
\newtheorem{mainthm}{Theorem}

\numberwithin{equation}{section}

\newtheorem{proposition}[theorem]{Proposition}
\newtheorem{lemma}[theorem]{Lemma}
\newtheorem{corollary}[theorem]{Corollary}
\theoremstyle{definition}
\newtheorem{definition}[theorem]{Definition}
\newtheorem{example}[theorem]{Example}
\theoremstyle{remark}
\newtheorem{remark}[theorem]{Remark}
\newcommand{\C}{\mathbb C}\newcommand{\Q}{\mathbb Q}\newcommand{\Z}{\mathbb Z}\newcommand{\F}{\mathcal F}\newcommand{\G}{\mathcal G}\newcommand{\dd}{\mathrm d}
\newcommand{\tr}{\operatorname{tr}}

\title[Flags and transversal imprimitivity of Painlev\'e equations]{Flags of foliations and transversal imprimitivity\\of the Painlev\'e equations}

\author[J. Nogueira]{Jefferson Nogueira}
\author[F. Reis]{Fernando Reis}

\thanks{Instituto Polit\'ecnico, Universidade Federal
	do Rio de Janeiro, Maca\'e, RJ, Brazil.
	\newline
	\textit{E-mail addresses:}
	\href{mailto:jefferson@macae.ufrj.br}
	{\texttt{jefferson@macae.ufrj.br}} (J. Nogueira),
	\href{mailto:fernandoreis@ipoli.macae.ufrj.br}
	{\texttt{fernandoreis@ipoli.macae.ufrj.br}} (F. Reis).}

\date{December 15, 2026}
\hypersetup{pdftitle={Flags of Foliations and Transversal Imprimitivity of the Painleve Equations},pdfauthor={Jefferson Nogueira and Fernando Reis}}
\begin{document}
\raggedbottom
\allowdisplaybreaks[1]
\setlength{\abovedisplayskip}{8.5pt plus 2pt minus 3pt}
\setlength{\belowdisplayskip}{8.5pt plus 2pt minus 3pt}
\begin{abstract}
We classify the transversally imprimitive equations in the six Painlev\'e
families, including the degenerate cases. They are precisely the equations
that admit a nonconstant rational first integral. We give two obstructions
to the existence of a flag of algebraic foliations on a finite algebraic
cover of the phase space. The first uses the lowest nonlinear homogeneous
term of the vector field along an algebraic solution. The second uses a
Laurent coefficient computed along a formal solution whose phase coordinates
are algebraically independent over the field of rational functions of time.
\end{abstract}

\maketitle
\section{Introduction}

Consider a second-order differential equation
\[
u''=f(t,u,u'),
\]
where $f\in\C(t,u,v)$ is a rational function and $v=u'$.
This equation determines a one-dimensional algebraic foliation
$\F_D$ on the affine space $X=\C^3$, with coordinates $(t,u,v)$,
defined by the rational vector field
\[
D=\frac{\partial}{\partial t}
+v\frac{\partial}{\partial u}
+f(t,u,v)\frac{\partial}{\partial v}.
\]

The study of differential equations from the point of view
of holomorphic foliations has developed in several
directions (see, for instance,
\cite{FallaThesis,FallaLoray,LeonScardua,LeonScarduaRigidity,LeonScarduaThird,LeonScarduaHill,LRS,Okamoto79}).
For related aspects of complex differential equations, we refer
to \cite{GuillotChazy,RebeloReisUniformization,RebeloReis}.
Motivated by the geometric approach to second-order
differential equations developed in
\cite{ReisThesis,ReisScarduaHill}, we study the existence
of flags of algebraic foliations associated with the
Painlev\'e equations.

Recall that two foliations $\F$ and $\G$ on a complex manifold
$M$, with $\dim\F<\dim\G$, form a flag of foliations if
$T\F\subset T\G$, where $T\F$ and $T\G$ denote their respective
tangent sheaves, regarded as subsheaves of $T_M$.
Geometrically, on the common regular locus of the two
foliations, the leaves of $\F$ are locally contained in
the leaves of $\G$.
Flags of holomorphic foliations have been studied in different
contexts (see, for instance,
\cite{BCL,CorreaSoares,LRS,MolFlags,SilvaLourenco}).

If the differential equation admits a nonconstant rational
first integral $I\in\C(t,u,v)$, that is, $D(I)=0$, then the
level sets of $I$ define a codimension-one algebraic foliation
$\G$ on $X$ such that $(\F_D,\G)$ is a flag of foliations.
The converse does not hold in general. For instance, Airy's
equation $u''=tu$ admits such a flag but has no nonconstant
rational first integral (Example~\ref{prop:radial-airy}).

It is therefore natural to ask whether, for the Painlev\'e
equations, the existence of such a flag on a finite algebraic
cover of the phase space implies the existence of a nonconstant
rational first integral on $X$ itself.

This question is closely related to the theory of the Galois
groupoid of a differential equation.
The existence of such a flag on a finite algebraic cover
corresponds to the notion of \emph{transversal imprimitivity}
\cite{CasaleCR,CasalePI,CW}.
This is one of the alternatives in the Cartan--Casale
classification of Galois groupoids as stated by Casale and
Weil \cite[Theorem~21]{CW}. The hypotheses on closed rational
forms of degrees one and two hold for all six Painlev\'e
families, as we verify in Remark~\ref{rem:closed-forms}.

For $P_{\rm I}$, Casale proved transversal primitivity
\cite[Proposition~2.6]{CasalePI}, whereas
for $P_{\rm VI}$ it follows from the results of Cantat and
Loray on invariant webs \cite[Proposition~5.3 and proof of Theorem~6.1, p.~2973]{CL}.
Casale and Weil studied $P_{\rm II}(0)$ and a subfamily of
$P_{\rm III}$ \cite[Corollary~15 and Proposition~17]{CW}.
Casale and Davy established maximality of the Galois groupoid
for very general parameter values
\cite[Theorem~1.5]{CD}. For their result on $P_{\rm II}(\alpha)$
with general $\alpha$, see \cite[Corollary~5.12]{CD}.

For $P_{\rm II}$, $P_{\rm III}$, $P_{\rm IV}$, and $P_{\rm V}$,
we determine transversal imprimitivity for each parameter value,
including the degenerate cases of $P_{\rm III}$ and $P_{\rm V}$.
This gives the following classification for the six families.

\begin{introthm}\label{thm:main}
	A Painlev\'e equation is transversally imprimitive if
	and only if it admits a nonconstant rational first
	integral. In the usual scalar parameters, these
	equivalent conditions hold precisely in the following
	cases:
	\begin{enumerate}
		\item $P_{\rm III}(\alpha,\beta,\gamma,\delta)$ with
		$\beta=\delta=0$ or $\alpha=\gamma=0$;
		\item $P_{\rm V}(\alpha,\beta,\gamma,\delta)$ with
		$\gamma=\delta=0$.
	\end{enumerate}
\end{introthm}

The cases listed in the theorem are classical examples of
integrability by quadratures \cite[p.~5]{AVT}, \cite[32.9.6 and 32.9.12]{DLMF}.
Propositions~\ref{prop:p3-quadrature} and~\ref{prop:p5-quadrature}
give the corresponding rational first integrals for $P_{\rm III}$
and $P_{\rm V}$, respectively.
For the related question of additional algebraic first integrals
of the extended Hamiltonian systems, see \.Zo{\l}\k{a}dek and
Filipuk \cite{ZoladekFilipuk}.

To prove the Main Theorem, we establish two necessary conditions
for a rational second-order differential equation to admit a flag
of algebraic foliations on a finite algebraic cover. They apply
under different hypotheses on a chosen solution.
Along an algebraic solution, the first condition involves the normal
variational equation and the first nonlinear homogeneous term of
$D$ in coordinates centred at the solution
(Theorem~\ref{thm:homogeneous}). The second is a residue condition
along a formal solution whose two phase coordinates are algebraically
independent over $\C(t)$ (Theorem~\ref{prop:resonant}).

\section{Flags of foliations and invariant directions}\label{sec:reduction}\label{sec:imprimitivity}
On a smooth complex algebraic threefold we consider flags formed by a
curve foliation and a codimension-one foliation. Their tangent sheaves
are saturated involutive subsheaves of the tangent bundle, so inclusion
can be checked at the generic point. No inclusion of the singular sets
is required. We use the terminology of \cite[Theorem~21]{CW}.

\begin{definition}[Transversal imprimitivity]
	\label{def:imprimitivity}\label{def:algflag}
	Let $D$ be a nonzero rational vector field on a smooth
	irreducible complex algebraic variety $M$ of dimension
	three. We say that $D$ is \emph{transversally imprimitive}
	if there exist a finite dominant morphism
	$\pi:\widetilde U\to U$, with $U\subset M$ a nonempty
	Zariski open subset and $\widetilde U$ smooth and
	irreducible, and a nonzero rational $1$-form $\omega$
	on $\widetilde U$ satisfying
	\begin{equation}\label{eq:imprimitivity}
		\omega(\pi^*D)=0,\qquad \omega\wedge d\omega=0.
	\end{equation}
	Otherwise, we say that $D$ is \emph{transversally primitive}.
\end{definition}
The two foliations then form a flag on $\widetilde U$. Equivalently,
one may impose \eqref{eq:imprimitivity} over a finite field extension
$E/\C(M)$. Indeed, normalization in $E$ gives a finite cover, smooth
after shrinking the base. By separability, derivations extend uniquely
to $E$ and commute with algebraic conjugation.

\begin{proposition}\label{thm:A}
Let $M$ be a smooth irreducible complex algebraic threefold, $D$ a rational
vector field on $M$ and $t\in\C(M)$ a rational function with $D(t)=1$.
Let $E/\C(M)$ be finite. Intersecting a tangent plane with $\ker dt$
gives a bijection between flags containing $\F_D$ over $E$ and vertical lines
$EY$ with $[D,Y]\in EY$. Its inverse sends $EY$ to $ED+EY$.
\end{proposition}
\begin{proof}
Since $dt(D)=1$, a plane containing $D$ is spanned by $D$ and a vertical
vector $Y$, unique up to scale. Its bracket $[D,Y]$ is vertical since
$[D,Y](t)=0$. Frobenius therefore gives the claimed equivalence.
\end{proof}

For $D=\partial_t+F_1\partial_x+F_2\partial_y$, the bracket with
$Y=\partial_x+r\partial_y$ has components
$-F_{1,x}-rF_{1,y}$ and $D(r)-F_{2,x}-rF_{2,y}$ on the time fibres.
Thus the slope equation is
\begin{equation}\label{slope}
 D(r)=F_{2,x}+(F_{2,y}-F_{1,x})r-F_{1,y}r^2 .
\end{equation}
Interchanging $x,y$ gives the complementary chart. For a scalar equation
$u''=f(t,u,u')$, the direction $\partial_v$ is excluded by
$[D,\partial_v]=-\partial_u-f_v\partial_v$. Every invariant direction
has a conormal $dv+a\,du$ on the fibres, with $a=-r$ and
$D(a)=a^2+f_v a-f_u$ (cf. \cite[Proposition~5.1(i)]{LRS}).
This is the equation for the $S$-function in \cite{AvellarS,DuartePS}.
\begin{proposition}\label{prop:equivtransfer}
Let $M_1,M_2$ be smooth irreducible complex algebraic threefolds with
algebraic curve foliations $\F_1,\F_2$. Suppose an irreducible variety
$Z$ admits dominant generically finite rational maps $\pi_i:Z\dashrightarrow M_i$
such that $\pi_1^*\F_1=\pi_2^*\F_2$ at the generic point. Then $\F_1$
admits a flag on a finite algebraic cover if and only if $\F_2$ does.
\end{proposition}
\begin{proof}
If a flag for $\F_1$ is defined over $E/\C(M_1)$ finite, a compositum
of $E$ and $\C(Z)$ over $\C(M_1)$ is finite over $\C(M_2)$. Pullback
preserves integrability and, by separability, nonvanishing of the
defining form. The converse follows by symmetry.
\end{proof}

In particular, an algebraic point transformation $(t,u)\mapsto(\Phi,\Psi)$ with
nonzero Jacobian and $D\Phi\ne0$ prolongs to a generically finite map
since $\partial_v(D\Psi/D\Phi)=(\Phi_t\Psi_u-\Phi_u\Psi_t)/(D\Phi)^2$.
Rescaling $D$ by a nonzero rational function preserves its foliation.
We record two elementary facts used below (cf. \cite{Bronstein05,Rosenlicht68}).
\begin{lemma}[Trace, norm and poles]\label{lem:poles-conjugation}
	\begin{enumerate}
		\item Let $(k,\delta)$ be a differential field of characteristic zero and $E/k$ a finite extension of degree $n$. The normalized trace
$T=n^{-1}\operatorname{Tr}_{E/k}$ commutes with $\delta$. If $h\in E$ satisfies $\delta h=ah+b$ with $a,b\in k$, then $T(h)$ satisfies the same equation over $k$. If $h\ne0$ and $b=0$, then $N=\operatorname{N}_{E/k}(h)\in k^*$ satisfies $\delta N/N=na$.
		\item Let $K=\C(t)$ and $D_R=\partial_t+R(t,q)\partial_q$, where $R\in K[q]$, and suppose $q'=R(t,q)$ has no solution algebraic over $K$. Every rational solution $H\in K(q)$ of $(D_R+B)H=A$, with $A,B\in K[q]$, belongs to $K[q]$. Moreover, if $N\in K(q)^*$ and $D_RN/N\in K[q]$, then $N\in K^*$.
	\end{enumerate}
\end{lemma}

\begin{proof}
	For (1), the unique extension of $\delta$ to $\overline k$ commutes with each of the $n$ embeddings $E\hookrightarrow\overline k$ over $k$. Differentiate the mean and the product of the images of $h$ under these embeddings.

	For (2), no irreducible polynomial $g\in K[q]$ of positive degree divides $D_Rg$, since its roots would otherwise be algebraic solutions of $q'=R$. Consequently, if $H$ has a pole of order $m>0$ along $g=0$, then $D_RH$ has a pole of order $m+1$, which cannot be cancelled by $BH$. Hence $H\in K[q]$. Similarly, each nonconstant irreducible factor of the numerator or denominator of $N$ in reduced form gives rise to a simple pole of $D_RN/N$. Thus $N\in K^*$.
\end{proof}
The projective equations used in the third and fifth families also share the following elementary property.

\begin{lemma}\label{lem:riccati-infty}
Consider $r'=Ar^2+Br+C$ with $A,B,C\in\C(t)$ regular at every finite nonzero time. Suppose a
solution algebraic over $\C(t)$ has a Puiseux branch at infinity along which $2Ar+B$ tends to a finite nonzero limit. Then
the solution is rational.
\end{lemma}
\begin{proof}
At each finite nonzero time the equation is holomorphic on the projective line, using $1/r$ at a
pole of $r$. Hence there is no branching over $\C^*$. Let $r_1$ be the branch in the statement and
$r_2$ its continuation once around infinity. The constant limit of $2Ar_1+B$ is unchanged by this
continuation. If $w=r_1-r_2$ were nonzero, subtraction of their equations would give
\[
 \frac{w'}{w}=A(r_1+r_2)+B.
\]
The left side is $O(t^{-1})$ for a nonzero Puiseux series, while the right side tends to the given
nonzero limit. Thus $r_2=r_1$. A loop around infinity generates the monodromy over $\C^*$, and the
branches of an irreducible algebraic function form one orbit. The solution has a single branch and
is rational.
\end{proof}

\begin{remark}[Closed forms]\label{rem:closed-forms}
For the six equations in \cite[32.2.1--32.2.6]{DLMF}, take
$\alpha_0=dt$ and $\gamma_0=m(du-v\,dt)\wedge(dv-f\,dt)$, with respective multipliers
\[
 1,\qquad 1,\qquad t/u^2,\qquad 1/u,\qquad
 \frac{t}{u(u-1)^2},\qquad\frac{t(t-1)}{u(u-1)(u-t)}.
\]
Then $\alpha_0(D)=1$, $\iota_D\gamma_0=0$ and
$d\gamma_0=(m_t+vm_u+mf_v)\,dt\wedge du\wedge dv=0$ by substitution.
These are the forms required in \cite[Theorem~21]{CW}.
\end{remark}

\section{Obstructions along algebraic solutions}\label{sec:obstruction}

Let $C$ be an irreducible invariant algebraic curve of a rational field $D$ on a smooth threefold.
Assume that $D$ is regular and nonzero at the generic point of $C$. Choose a rational time $t$,
regular and nonconstant on $C$. Then $D(t)|_C\ne0$ in $k=\C(C)$. Dividing by $D(t)$ gives $D(t)=1$,
and $k$ is a finite extension of $\C(t)$ with the induced derivation.

Let $\eta_C$ be the generic point of $C$, and let $R=\mathcal O_{M,\eta_C}$. This is a
regular local ring of dimension two with residue field $k$. Choose a regular system
of parameters $x,y$ in $R$. Its completion is isomorphic to $k[[x,y]]$ as a
$\C(t)$-algebra. Indeed, since $k/\C(t)$ is finite and separable, a primitive element
of $k$ lifts to a root in $\widehat R$ of its minimal polynomial over $\C(t)$,
by Hensel's lemma. This gives a coefficient field $k$ in $\widehat R$. The
derivation $D$ preserves the maximal ideal of $R$ and its powers, and hence extends
to $\widehat R$. Differentiating the minimal polynomial of the lifted element
shows that the coefficient field is stable under $D$. Thus in the completed ring
we can write
\[
 D=\partial_t+F(t,z)\cdot\nabla_z,\qquad z=(x,y),\quad F(t,0)=0,
 \qquad A(t)=\partial_z F(t,0),
\]
where $\partial_t$ denotes the derivation of $k$ extending $d/dt$. The equation
$z'=Az$ is the first normal variational equation along $C$ (cf. \cite[\S1.2]{CW}).
A line spanned by $w$ over an extension of $k$ is invariant for this equation if
$w'-Aw$ is a multiple of $w$. Write $k[x,y]_j$ for the homogeneous polynomials of
degree $j$. The field of fractions of $R$ embeds in that of $\widehat R$, and a finite extension of the former embeds in an algebraic closure of the latter.
Consequently an algebraic invariant direction of $D$ yields an invariant direction
over an algebraic extension of $\operatorname{Frac}(k[[x,y]])$.

\Needspace{14\baselineskip}
\begin{mainthm}[A homogeneous obstruction]\label{thm:homogeneous}
Let $D$ be a rational vector field on a smooth irreducible complex algebraic
threefold, regular at the generic point of an invariant irreducible algebraic
curve $C$. Let $t$ be a rational function regular there, nonconstant on $C$,
with $D(t)=1$. Put $k=\C(C)$, with the derivation extending $d/dt$.
Suppose that in formal transverse coordinates $z=(x,y)$ along $C$,
\[
 D=\partial_t+F(t,z)\cdot\nabla_z,\qquad
 F(t,z)=A(t)z+B_m(t,z)+O(|z|^{m+1}),
\]
where $A\in\mathfrak{sl}_2(k)$, $m\ge2$ is an integer and
$B_m\in k[x,y]_m^2$. Assume that $z'=Az$ has no invariant line over
any finite algebraic extension of $k$. If $D$ admits a flag on a finite
algebraic cover, there exists $W\in k[x,y]_{m+1}$ satisfying
\begin{equation}\label{eq:forcing}
 D_0W=(m-1)\det(z,B_m),\qquad D_0=\partial_t+(Az)\cdot\nabla_z.
\end{equation}
\end{mainthm}
The difficulty is that a defining form of the flag may vanish along $C$. We first determine the
lowest nonzero term of its vertical direction.

\begin{lemma}[Homogeneous polynomials and invariant equations]\label{lem:homogeneous_poles}
Let $k/\C(t)$ be finite with the extended derivation $\partial_t$,
$z=(x,y)$, $A\in\operatorname{Mat}_2(k)$ and
$D_0=\partial_t+(Az)\cdot\nabla_z$. Suppose $z'=Az$ has no invariant line
over any finite algebraic extension of $k$. No nonzero homogeneous
$P\in k[x,y]$ of positive degree satisfies $D_0P=cP$ with $c\in k$.
Moreover, if $D=\partial_t+F\cdot\nabla_z$ with $F\in k[[x,y]]^2$ and
$F=Az+O(|z|^2)$, no nonzero nonunit $g\in k[[x,y]]$ satisfies $Dg\in(g)$.
\end{lemma}
\begin{proof}
Factor $P$ over an algebraic closure of $k$. If $\ell$ occurs with multiplicity $e$, the identity
$D_0P=cP$, divided by $\ell^{e-1}$ and reduced modulo $\ell$, gives $\ell\mid D_0\ell$. Thus
$\ell=0$ would be an invariant line. For the second assertion, write $Dg=Kg$ and take the first
nonzero homogeneous term $g_j$ of $g$. It satisfies $D_0g_j=K(t,0)g_j$, which the first assertion
excludes for $j>0$. See also \cite{RipollSebag,WeilDarboux}.
\end{proof}

\begin{lemma}[Radial initial direction]\label{lem:binary}
Let $k/\C(t)$ be finite with the extended derivation $\partial_t$.
Put $R=k[[x,y]]$, $z=(x,y)$ and $D=\partial_t+F\cdot\nabla_z$, where
$F\in R^2$ and $F=Az+O(|z|^2)$ with $A\in\operatorname{Mat}_2(k)$.
Assume that $z'=Az$ has no invariant line over any finite algebraic
extension of $k$. Every $D$-invariant vertical line over an algebraic
extension of $\operatorname{Frac}R$ is defined over $\operatorname{Frac}R$
and has a generator $Y\in R^2$ with $Y=z+O(|z|^2)$.
\end{lemma}
\begin{proof}
Let $d$ be the number of distinct conjugates of the line over
$\operatorname{Frac}R$. Their union has a homogeneous equation $P(z;w)=0$ of degree $d$ in the
direction variable $w=(w_1,w_2)$. Homogenizing the minimal polynomial of a slope gives such an
equation. Since $R$ is factorial, we may take its coefficients in $R$ with no common irreducible
factor.

For a generator $Y$ of one of these lines, invariance gives $DY=(\partial_zF)Y+hY$. Set
\[
 \widehat D=D+((\partial_zF)w)\cdot\nabla_w.
\]
Then $\widehat D\det(w,Y)=(\tr(\partial_zF)+h)\det(w,Y)$. Multiplication over the conjugates gives
$\widehat DP=KP$ with $K\in\operatorname{Frac}R$. A denominator of $K$ would divide every
coefficient of $P$, so $K\in R$. At $z=0$ the same identity makes $P(0;w)$ an invariant homogeneous
equation for $w'=Aw$. Lemma~\ref{lem:homogeneous_poles} gives $P(0;w)=0$.

We claim that $d=1$. Suppose, by contradiction, that $d\ge2$. Let $\Delta\in R$ be the
discriminant of the binary form $P$. Since the conjugate directions are distinct, $\Delta\ne0$.
On the other hand, $P(0;w)=0$ implies $\Delta(0)=0$, since the discriminant is homogeneous
of degree $2(d-1)>0$ in the coefficients of $P$. We shall see that $\Delta$ defines an
invariant equation. Write $J=\partial_zF$. If $P$ is factored into linear forms in $w$,
the discriminant is, up to the choice of normalization, the product of the squares of
the determinants of all pairs of these forms. In particular,
\[
 \Delta(cP)=c^{2(d-1)}\Delta(P),\qquad
 \Delta(P(z;Mw))=(\det M)^{d(d-1)}\Delta(P).
\]
Now $DP=KP-(Jw)\cdot\nabla_wP$, where $D$ acts on the coefficients of $P$. The two
identities, differentiated at $c=1$ and $M=I$, respectively, give
\[
 D\Delta=\bigl(2(d-1)K-d(d-1)\tr J\bigr)\Delta.
\]
Thus $\Delta$ is a nonzero nonunit of $R$ satisfying $D\Delta\in(\Delta)$. This contradicts
the second assertion of Lemma~\ref{lem:homogeneous_poles} and proves the claim.

It remains to find the initial term of this single line. Let $P_j(z;w)$ be the first nonzero part
of $P$ homogeneous in $z$. In its invariance equation, set $w=z$. Then
\[
 D_0\bigl(P_j(z;z)\bigr)=K(t,0)P_j(z;z).
\]
Since $P_j(z;z)$ has positive degree unless it vanishes, Lemma~\ref{lem:homogeneous_poles} gives $P_j(z;z)=0$. The form
$P_j$ is linear in $w$, so $P_j=Q(z)(xw_2-yw_1)$. The determinant has cofactor $\tr A$ for the
simultaneous linear action on $z,w$. Hence $D_0Q=(K(t,0)-\tr A)Q$. The same assertion of Lemma~\ref{lem:homogeneous_poles}
gives $Q\in k^*$. Dividing $P$ by $Q$ makes its initial term $xw_2-yw_1$. Writing the resulting equation
as $a(z)w_2-b(z)w_1=0$ gives $a(z)=x+O(|z|^2)$ and $b(z)=y+O(|z|^2)$. Hence the vector
$(a,b)$ is the desired generator.
\end{proof}
\begin{proof}[Proof of Theorem~\ref{thm:homogeneous}]
Suppose a flag exists on a finite algebraic cover. Proposition~\ref{thm:A}
gives an invariant vertical line. The embedding of the local ring into its
completion at the generic point of $C$ gives a line over an algebraic extension
of $\operatorname{Frac}(k[[x,y]])$. By Lemma~\ref{lem:binary} it has a generator
$Y=(Y_1,Y_2)$ with $Y_1=x+O(|z|^2)$ and $Y_2=y+O(|z|^2)$. As the linear terms are independent, the
components have no common nonunit factor. Invariance of the line means that
\[
 DY-(\partial_zF)Y=hY
\]
for some $h\in\operatorname{Frac}(k[[x,y]])$. Since the left-hand side has coefficients
in $k[[x,y]]$ and $Y_1,Y_2$ are relatively prime, we have $h\in k[[x,y]]$. Moreover, the
terms of degree one on the left are $Az-Az=0$, and hence $h(t,0)=0$.

Put $w=\det(z,Y)=xY_2-yY_1$. We have $w=O(|z|^3)$. Since $D(z)=F$ and
$D(Y)=(\partial_zF)Y+hY$, differentiation gives
\[
 Dw-hw=\det(F,Y)+\det(z,(\partial_zF)Y).
\]
For any $2\times2$ matrix $A$ we have
\[
 \det(Az,Y)+\det(z,AY)=(\tr A)\det(z,Y).
\]
In our case this expression is zero. The remaining terms of degree $m+1$ are
$\det(B_m,z)+\det(z,(\partial_zB_m)z)$. By Euler's identity
$(\partial_zB_m)z=mB_m$ their sum is $(m-1)\det(z,B_m)$. Consequently
\[
 Dw-hw=(m-1)\det(z,B_m)+O(|z|^{m+2}).
\]
Now $w$ has order at least three. If its first nonzero term $w_j$ had degree $j<m+1$, the last
identity would give $D_0w_j=0$, contrary to Lemma~\ref{lem:homogeneous_poles}. The terms of degree
$m+1$ give \eqref{eq:forcing} with $W=w_{m+1}$, including the case $w_{m+1}=0$. By construction $W$ has coefficients in $k$.
For a related bracket calculation see \cite[Lemma~8.1]{LRS}.
\end{proof}

\begin{example}\label{prop:radial-airy}
For Airy's equation $u''=tu$ the Euler field $u\partial_u+v\partial_v$
commutes with $D$. Their span defines a flag with conormal
$u\,dv-v\,du+(v^2-tu^2)\,dt$, singular along the zero solution.
The linear system has no invariant algebraic line. Indeed, such a line
would give $r'+r^2=t$ with $r$ algebraic. A fundamental matrix is entire
and invertible, so the projective solution has no finite branching.
It would be rational, contrary to $r\sim\pm t^{1/2}$ at infinity.

If $P/Q$ is a nonzero rational first integral in lowest terms over
$\C(t)[u,v]$, then $DP=hP$ and $DQ=hQ$ with $h\in\C(t)$ by coprimality
and preservation of homogeneous degree. Each nonzero homogeneous component
has the same cofactor, hence degree zero by Lemma~\ref{lem:homogeneous_poles}.
Thus $P/Q\in\C(t)$ and is constant. This illustrates why the argument
for Theorem~\ref{thm:homogeneous} must allow the defining form to vanish
along the solution.
\end{example}

\subsection{An invariant Riccati equation}\label{sec:divisor}

We next consider systems with an invariant hypersurface $p=0$ on which the
restricted equation is a Riccati equation. A generically finite substitution
produces a field whose normal linear variational equation induces this Riccati
equation on the projective line.

\begin{corollary}\label{prop:ham-riccati}
Consider the system
\[
 q'=R(t,q)+S(t,q)p,\qquad
 p'=-R_q(t,q)p-\tfrac12 S_q(t,q)p^2,
\]
where $R=Aq^2+Bq+C$ with $A,B,C\in\C(t)$, and $S\in\C(t)[q]$ has degree at most four in $q$.
Assume that $A\ne0$ and that $q'=R$ has no algebraic solution over $\C(t)$. If the
system admits a flag on a finite algebraic cover, then
\[
 (D_R-2R_q)H=S,\qquad D_R=\partial_t+R\partial_q,
\]
has a solution $H\in\C(t)[q]$ of degree at most four.
\end{corollary}
\begin{proof}
Make the generically finite substitution $q=x/y$, $p=y^2/2$, leaving $t$ fixed.
Differentiation gives, with $q=x/y$ on the right,
\[
 \begin{aligned}
 x'&=y(R-qR_q/2)+y^3(S/2-qS_q/8),\\
 y'&=-yR_q/2-y^3S_q/8.
 \end{aligned}
\]
The degree bounds ensure that these expressions are polynomials in $x,y$.
The origin is a solution. Its normal linear system is
\[
 x'=Bx/2+Cy,\qquad y'=-Ax-By/2.
\]
This system has trace zero and induces $q'=R$ on the projective line. Since
$A\ne0$, the line $y=0$ is not invariant. Every other invariant line would
give an algebraic solution of $q'=R$, contrary to the hypothesis. Pullback of a flag is legitimate by
Proposition~\ref{prop:equivtransfer}. Denote by $B_3$ the cubic part of the
transformed field. The displayed equations give
\[
 \det(z,B_3)=-y^4S(t,x/y)/2.
\]
If $S=0$ the conclusion is immediate. Otherwise Theorem~\ref{thm:homogeneous}
gives a quartic $W$ satisfying $D_0W=-y^4S(t,x/y)$. Write
$W=-y^4H(t,x/y)$, with $H\in\C(t)[q]$ of degree at most four. Using
$D_0q=R$ and $D_0y=-R_qy/2$ and dividing by $-y^4$, we obtain the stated equation.
\end{proof}

\subsection{A Riccati equation with two constant solutions}\label{sec:split-riccati}
When the restricted Riccati equation has two constant solutions, a simple pole in the time
coefficient can still exclude a flag. We will use this observation for both the third and the fifth
equations.

\Needspace{9\baselineskip}
\begin{proposition}\label{prop:split-riccati}
Let $R(q)\in\C[q]$ be of degree two with distinct roots, and let $\chi(t)\in\C(t)$ have a simple
pole at some finite time $t_*$ (other poles are allowed). Then the system
\begin{equation}\label{eq:split-hamiltonian}
 q'=R(q)(1+2\chi(t)p),\qquad p'=-R'(q)(p+\chi(t)p^2)
\end{equation}
has no invariant vertical line over any finite algebraic extension of
$\C(t,q,p)$ and hence admits no flag on a finite algebraic cover.
\end{proposition}
\begin{proof}
In \eqref{eq:split-hamiltonian} make the birational change $k=R(q)p$ and write $L=R'/R$. The equations become
\[
 q'=R+2\chi k,\qquad k'=\chi L k^2.
\]
Set $D_R=\partial_t+R\partial_q$. Its constants in $\overline{\C(t,q)}$ are $\C$. Indeed, if
$r_1,r_2$ are the roots of $R$, then $w=(q-r_1)/(q-r_2)$ satisfies $w'=cw$ with $c\in\C^*$. The
Laurent coefficients of a rational first integral in $w$ satisfy $h_n'+nch_n=0$. For $n\ne0$ the
logarithmic derivative of a nonzero rational function of $t$ tends to zero at infinity, so $h_n=0$.
The constant coefficient belongs to $\C$. For an algebraic first integral, differentiation of its
monic minimal polynomial forces every coefficient to be a rational first integral. This proves the
assertion.

We shall also use the simple pole of $\chi$. For $B\in\C(q)$ and $V\in\C(q)^*$, the equation
\begin{equation}\label{eq:split-simple-pole}
 (D_R+B)U=\chi(t)V(q)
\end{equation}
has no algebraic solution. Its normalized trace would be rational by Lemma~\ref{lem:poles-conjugation}(1). A pole of order $m>0$ at $t_*$
would give a pole of order $m+1$ in $\partial_tU$, while $R\partial_q U+BU$ has order at most $m$
and the right-hand side has order one. A rational solution regular at $t_*$ would make the entire
left-hand side regular there.

By Proposition~\ref{thm:A}, it suffices to exclude invariant vertical lines. Neither coordinate direction is invariant, since $F_k=2\chi\ne0$ and $G_q=\chi L'k^2\ne0$, where $F=q'$
and $G=k'$. Indeed $L'$ is nonzero because $R$ has degree two. Any invariant line defined over a
finite algebraic extension can therefore be written $\partial_q+r\partial_k$ with $r\ne0$. Its
invariance equation \eqref{slope} is
\begin{equation}\label{eq:split-slope}
 D(r)=\chi L'k^2+(2\chi Lk-R')r-2\chi r^2.
\end{equation}
At the generic point of $k=0$, expand $r$ in Puiseux powers of $k$ over $\overline{\C(t,q)}$.
Denote its initial exponent by $\lambda$. In the coefficient of lowest order the derivation acts on
the coefficients by $D_R$, since $q'=R+O(k)$ and $k'=O(k^2)$.

If $\lambda\le0$, the reciprocal $H=1/r$ has nonnegative order. Reducing its equation
$D(H)=F_k+(F_q-G_k)H-G_qH^2$ at $k=0$ gives $(D_R-R')H_0=2\chi$. This contradicts
\eqref{eq:split-simple-pole}, even if $H_0=0$. Hence $\lambda>0$. If $\lambda>2$, the term $\chi L'
k^2$ in \eqref{eq:split-slope} cannot be cancelled. If $\lambda=2$, the first coefficient satisfies
$(D_R+R')h=\chi L'$, again impossible. For $0<\lambda<2$ the first coefficient $h\ne0$ satisfies
$(D_R+R')h=0$. Since $D_R R=RR'$, $D_R(hR)=0$ and the constant field calculation gives $h=C/R$ with $C\in\C^*$.

Rewrite \eqref{eq:split-slope} as
\[
 (D_R+R')r=\chi\bigl(L'k^2+2Lkr-2r^2-2k\partial_qr-Lk^2\partial_kr\bigr).
\]
Let $\mu=\min(2,2\lambda,\lambda+1)$, which is strictly greater than $\lambda$. At this exponent
the right-hand coefficient is $\chi V$ with
\[
 V=\begin{cases}
 -2h^2,&0<\lambda<1,\\
 L'+Lh-2h^2-2h_q,&\lambda=1,\\
 L',&1<\lambda<2.
 \end{cases}
\]
Higher coefficients of $r$ do not enter these expressions because their exponents are strictly
larger than $\lambda$. In the middle case substitution gives
\[
 R^2 V=RR''-(R')^2+3CR'-2C^2.
\]
Its quadratic coefficient is $-2A^2\ne0$, where $A$ is the leading coefficient of $R$. In all three
cases $V\in\C(q)^*$. The coefficient at $\mu$ (taken as zero if absent) would solve $(D_R+R')U=\chi
V$, which is impossible by \eqref{eq:split-simple-pole}. This excludes every branch and completes
the proof.
\end{proof}

\section{An obstruction along formal solutions}\label{sec:formal-obstruction}
In a ramified Laurent field $k_e=\C((t^{-1/e}))$, $e\ge1$, write
$[t^{-1}]f$ for the coefficient of $t^{-1}$. The residue of $f\,dt$
in the parameter $t^{-1/e}$ is $-e[t^{-1}]f$. In particular,
$[t^{-1}]f'=0$ in every finite ramification.
\Needspace{9\baselineskip}
\begin{lemma}[Formal linear diagonalization]\label{lem:formal-diagonalization}
Let $e\ge1$ be an integer, $k=\C((t^{-1/e}))$ and let $A\in\mathfrak{sl}_2(k)$ have the form
\[
 A=t^r\operatorname{diag}(\lambda_*,-\lambda_*)+O(t^{r-a}),
 \qquad \lambda_*\in\C^*,\quad r\in\tfrac1e\Z_{\ge0},\quad a>0.
\]
Then a time-dependent linear change $z=M(t)w$, with $\det M=1$ and
$M=I+O(t^{-a})$ over $k$, transforms
$z'=Az$ into $w'=\operatorname{diag}(\lambda,-\lambda)w$, where $\lambda\sim\lambda_*t^r$.
\end{lemma}
\begin{proof}
Write $A=\left(\begin{smallmatrix}d&b\\c&-d\end{smallmatrix}\right)$. A direction $(1,u)$ near the
first axis satisfies $u'=c-2du-bu^2$. Thus we seek a fixed point of the map
\[
 u\longmapsto\frac{c-u'-bu^2}{2d}
\]
in the set of series $u=O(t^{-a})$. This set is complete in the valuation topology. The
map preserves it, since $c,b=O(t^{r-a})$ and $d\sim\lambda_*t^r$. If $u_1-u_2=O(t^{-m})$
with $m\ge a$, the derivative term in the difference of their images is
$O(t^{-m-r-1})$ and the quadratic term is $O(t^{-m-2a})$. Thus the order improves by
at least $\min(r+1,2a)>0$. Successive iteration starting with zero gives a unique fixed
point in this set. In the other chart, the equation for the direction $(v,1)$ is
$v'=b+2dv-cv^2$. Writing it as $v=(v'-b+cv^2)/(2d)$ gives the same conclusion
$v=O(t^{-a})$. These invariant columns form a matrix of determinant $1-uv$. Dividing the second
column by this unit makes its determinant one without changing either invariant direction or its
estimate. The transformed system is diagonal and trace free since $\det M=1$. Its first diagonal
entry is $d+bu\sim\lambda_*t^r$.
\end{proof}

\Needspace{9\baselineskip}
\begin{lemma}[Taylor coefficients along a formal solution]\label{lem:generic-point}
Let $K=\C(t)$, $L=K(z_1,z_2)$ and $D=\partial_t+F_1\partial_{z_1}+F_2\partial_{z_2}$, with $F_i\in
L$. Let $h=(h_1,h_2)$ be a formal solution of $z'=F(t,z)$ in $k^2$, where $k=\C((t^{-1/e}))$ for an integer $e\ge1$, and
assume its coordinates are algebraically independent over $K$. An invariant vertical direction
algebraic over $L$ has, after $z=h+Z$, a Taylor expansion through degree two with coefficients in a
finite ramified Laurent extension of $k$. Its value at $Z=0$ is a nonzero direction, and its
invariance equation holds through degree two.
\end{lemma}
\begin{proof}
Write the direction as $(1,r)$ after interchanging coordinates if necessary,
and let $P\in L[T]$ be the monic minimal polynomial of $r$.
By independence, $z\mapsto h+Z$ embeds $L$ into $k[[Z_1,Z_2]]$ with every
nonzero element mapping to a unit. In particular the discriminant of $P$
is a unit. A simple root of $P(t,h,T)$ lies in a finite ramification $k'$
by Newton--Puiseux and lifts uniquely to a root in $k'[[Z_1,Z_2]]$ by
Hensel's lemma. This extends the embedding to $L(r)$, with first component
of the direction equal to one. The chain rule intertwines $D$ with
$\partial_t+(F(t,h+Z)-h')\cdot\nabla_Z$ on $L$, and hence on $L(r)$
by separability. The latter derivation preserves all powers of $(Z)$
since $h'=F(t,h)$, proving the assertion.
\end{proof}

\Needspace{21\baselineskip}
\begin{mainthm}[A residue obstruction]\label{prop:resonant}
Let $D=\partial_t+F_1\partial_{z_1}+F_2\partial_{z_2}$ with
$F_1,F_2\in\C(t,z_1,z_2)$. Fix an integer $e\ge1$ and put
$k=\C((t^{-1/e}))$. Let $h\in k^2$ solve $h_i'=F_i(t,h)$ and assume
that $h_1,h_2$ are algebraically independent over $\C(t)$. Suppose that
after translation by $h$ and a time-preserving formal change of phase
coordinates over $k$ fixing the origin and having invertible linear part,
the equations $x'=F$, $y'=G$ take the form
\[
 F=\lambda x+\sum_{2\le i+j\le3}a_{ij}x^iy^j+O(|z|^4),\qquad
 G=-\lambda y+\sum_{2\le i+j\le3}b_{ij}x^iy^j+O(|z|^4),
\]
where $z=(x,y)$, $\lambda,a_{ij},b_{ij}\in k$ and $\lambda\sim\lambda_*t^r$ with $\lambda_*\in\C^*$ and $r\ge0$.
Let $u,v,p,q\in k$ be the unique solutions of
\begin{align*}
 u'+3\lambda u=2b_{20},&\qquad v'+\lambda v=b_{11},\\
 p'-\lambda p=a_{11},&\qquad q'-3\lambda q=2a_{02},
\end{align*}
and put
\begin{align*}
 R_x&=b_{12}+(b_{02}-a_{11})v-a_{02}u,\\
 R_y&=a_{21}+(a_{20}-b_{11})p-b_{20}q.
\end{align*}
If $D$ admits a flag on a finite algebraic cover, then at least one of
$[t^{-1}]R_x$ and $[t^{-1}]R_y$ vanishes. Moreover, if
\begin{equation}\label{eq:residue-div}
 2a_{20}+b_{11}=a_{11}+2b_{02}=a_{21}+b_{12}=0,
\end{equation}
then $[t^{-1}]R_y=-[t^{-1}]R_x$. In this case the existence of a flag implies
\begin{equation}\label{eq:resonance-final}
 [t^{-1}]\mathcal R=0,\qquad \mathcal R=-\tfrac12 R_x.
\end{equation}
\end{mainthm}

The three identities in \eqref{eq:residue-div} hold, in particular, if $F_x+G_y=0$.
They involve only the indicated coefficients of the second and third homogeneous
terms of the field.

\begin{proof}
For any nonzero integer $n$, the linear equation $w'+n\lambda w=f$ has a unique
solution in $k$. Indeed, the map $w\mapsto(f-w')/(n\lambda)$ increases the
valuation of a difference by at least $r+1>0$. Iteration starting with zero
therefore gives the solution, and the same estimate gives uniqueness, also after
any finite ramification.

If a flag exists, Proposition~\ref{thm:A} yields an algebraic invariant vertical
direction. By Lemma~\ref{lem:generic-point}, it admits a formal
generator whose value at the centre of the translated coordinates is nonzero.
A time-preserving invertible formal change of phase coordinates transports this
generator by its phase Jacobian. The bracket condition is preserved by the chain
rule. We work over a finite ramification containing the coefficients of the
resulting generator. Let $F_j,G_j$ denote the homogeneous parts of degree $j$ of
$F,G$, respectively, and set $D_0=\partial_t+\lambda(x\partial_x-y\partial_y)$.

If the first component of the generator is a unit, divide by it and write the
direction as $\partial_x+\xi\partial_y$. By \eqref{slope},
\[
 D(\xi)=G_x+(G_y-F_x)\xi-F_y\xi^2.
\]
Its constant term $\xi_0$ satisfies $\xi_0'+2\lambda\xi_0=0$, so $\xi_0=0$.
Writing $\xi=\xi_1+\xi_2+O(|z|^3)$, comparison of terms of degree one and two gives
\begin{align*}
 (D_0+2\lambda)\xi_1&=G_{2,x},\\
 (D_0+2\lambda)\xi_2&=G_{3,x}+(G_{2,y}-F_{2,x})\xi_1
                       -F_2\xi_{1,x}-G_2\xi_{1,y}.
\end{align*}
Here $F_y$ has no constant term, so the term $F_y\xi^2$ does not contribute in
these degrees. The first equation gives $\xi_1=ux+vy$. Denote by $\rho$ the
coefficient of $y^2$ in $\xi_2$. Since $(x\partial_x-y\partial_y)y^2=-2y^2$,
comparison of the coefficients of $y^2$ in the second equation yields
\[
 \rho'=b_{12}+(2b_{02}-a_{11})v-a_{02}u-b_{02}v=R_x.
\]
Thus $[t^{-1}]R_x=0$.

If the second component is a unit, write the generator as
$\eta\partial_x+\partial_y$ and interchange $x,y$ and $F,G$ and
replace $\lambda$ by $-\lambda$. The same calculation gives linear
part $px+qy$ for $\eta$ and derivative
$a_{21}+(a_{20}-b_{11})p-b_{20}q=R_y$ for its coefficient of $x^2$.
Thus $[t^{-1}]R_y=0$ in this chart. At least one chart applies.

Under \eqref{eq:residue-div}, the sum of the right-hand sides becomes
\[
 R_x+R_y=-a_{02}u-b_{20}q-\tfrac32(a_{11}v+b_{11}p).
\]
But $(uq)'=2b_{20}q+2a_{02}u$ and $(vp)'=b_{11}p+a_{11}v$ by the four
linear equations in the statement. Hence $R_x+R_y=-\frac12(uq)'-\frac32(vp)'$.
Taking the coefficient of $t^{-1}$ proves the last assertion.
\end{proof}

\Needspace{14\baselineskip}
\begin{lemma}[A normalized coefficient formula]\label{lem:mechanical}
Let $k=\C((t^{-1/N}))$ for some integer $N\ge1$. Consider a formal system
over $k$ of the form
\[
 X'=Y+e(t)X,\qquad Y'=\ell^2X-e(t)Y+AX^2+BX^3+O(|(X,Y)|^4).
\]
Assume that $\ell\sim\ell_*t^r$ with $\ell_*\in\C^*$ and $r\ge0$, and that
$e$, $B/\ell^2$ and $A^2/\ell^4$ are all $O(t^{-1})$. After a finite ramification,
choose $\rho$ with $\rho^2=2\ell$ and set
\[
 X=(x-y)/\rho,\qquad Y=\rho(x+y)/2.
\]
Apply a further linear change of determinant one of the form $I+O(t^{-r-1})$
that diagonalizes the linear part with first entry $\lambda\sim\ell$.
Let $a_{ij},b_{ij}$ denote the coefficients of $x^iy^j$ in the two phase
components in the final coordinates. Let $u,v$ be the unique ramified
Laurent solutions of $u'+3\lambda u=2b_{20}$ and $v'+\lambda v=b_{11}$.
Then \eqref{eq:residue-div} holds and the coefficient
$\mathcal R=-\tfrac12\bigl(b_{12}+(b_{02}-a_{11})v-a_{02}u\bigr)$ satisfies
\[
 [t^{-1}]\mathcal R=[t^{-1}]\left(-\frac{3B}{8\ell^2}+\frac{5A^2}{12\ell^4}\right).
\]
\end{lemma}
\begin{proof}
The first change has determinant one. Since $\ell'/\ell=O(t^{-1})$, the linear
part becomes $\operatorname{diag}(\ell,-\ell)+O(t^{-1})$. The quadratic and cubic parts of both components are,
respectively, $c(x-y)^2$ and $d(x-y)^3$, where
$c=A/\rho^3$ and $d=B/\rho^4$.
Lemma~\ref{lem:formal-diagonalization} with $a=r+1$ gives the required linear change of determinant
one of the form $I+O(t^{-r-1})$ and diagonal coefficients $\lambda,-\lambda$,
with $\lambda=\ell(1+O(t^{-r-1}))$. The quadratic coefficients are altered by
$O(ct^{-r-1})$, and the cubic coefficients by $O(dt^{-r-1})$.
The divergence of the phase components vanishes through degree two, and this
property is preserved by the linear changes of determinant one. Thus
\eqref{eq:residue-div} holds. In the notation of Theorem~\ref{prop:resonant},
\[
 u=\frac{2c}{3\ell}+O\left(\frac{c}{\ell}t^{-r-1}\right),\qquad
 v=-\frac{2c}{\ell}+O\left(\frac{c}{\ell}t^{-r-1}\right).
\]
These estimates follow from the iteration solving the two linear equations for
$u,v$. The relevant coefficients are $b_{12}=3d+O(dt^{-r-1})$,
$b_{02}-a_{11}=3c+O(ct^{-r-1})$, and $a_{02}=c+O(ct^{-r-1})$.
It follows that
\[
 R_x=3d-\frac{20c^2}{3\ell}+O(dt^{-r-1})+O((c^2/\ell)t^{-r-1}).
\]
The two error terms have order strictly below $-1$ by the hypotheses. Substitution
of $c,d$ and $\mathcal R=-R_x/2$ proves the formula, including when $A$ or $B$
vanishes identically.
\end{proof}

\subsection{Algebraic independence of a formal solution}\label{sec:completion}
\begin{lemma}[Transcendence degree of formal solutions]\label{lem:analytic-transfer}
Let $K=\C(t)$, $D=\partial_t+F\partial_q+G\partial_p$ with $F,G\in K[q,p]$,
and $h=(h_1,h_2)\in\C((t^{-1/e}))^2$, $e\ge1$, a solution of $q'=F$, $p'=G$.
Suppose at least one coordinate is transcendental over $K$. Either of
the following assumptions implies that $h_1,h_2$ are algebraically
independent over $K$.
\begin{enumerate}
\item $K[q,p]$ has no nonzero proper $D$-invariant principal ideal.
\item Every local analytic solution at an ordinary time generates a
field of transcendence degree zero or two over $K$.
\end{enumerate}
\end{lemma}
\begin{proof}
Otherwise the kernel of evaluation at $h$ in $K[q,p]$ is a prime ideal
of height one, hence principal. It is invariant by differentiation,
contradicting (1).

Under (2), this ideal defines an irreducible invariant surface in
$(t,q,p)$ after taking the Zariski closure. Assume $h_1$ transcendental
after interchanging the coordinates if necessary. For each $n\ge1$,
the monomials $t^i h_1^j$ with $i,j\ge0$, $i+j\le n$, are independent over
the constant field $\C$ and have nonzero Wronskian. Indeed, dividing by
the first member and expanding along the column of $1$ reduces the
Wronskian criterion to the derivatives of the other members by induction.
Computed with $D$ on the monomials $t^iq^j$, these Wronskians are
nonzero rational functions on the surface. By Baire's theorem there is
a smooth point over an ordinary time where all are defined and nonzero.
The analytic trajectory through this point lies on the surface, and
its $q$ coordinate is transcendental over $K$ since any polynomial
relation would annihilate one of the Wronskians. This gives transcendence
degree one, contrary to (2).
\end{proof}

\begin{lemma}[Rationality of algebraic branches]\label{lem:algebraic-rational}
In the scalar normalizations of \cite[32.2.2--32.2.5]{DLMF}, let all parameters be complex.
\begin{enumerate}
\item For $P_{\rm III}(\alpha,\beta,1,-1)$ or $P_{\rm V}(\alpha,\beta,\gamma,-1/2)$
with $\alpha\beta\ne0$ in the fifth family, every solution in $\C((t^{-1}))$
algebraic over $\C(t)$ is rational.
\item For $P_{\rm II}(\alpha)$ and $P_{\rm IV}(a_0,b_0)$ with $b_0\ne0$
in the fourth family, every algebraic solution is rational.
\end{enumerate}
\end{lemma}
\begin{proof}
Algebraic Puiseux germs converge. By \cite[Theorem~1.1]{Shimomura} they
continue meromorphically across ordinary times. Thus the connected cover of
branches is unramified over $\C^*$ in (1) and over $\C$ in (2).
In (1) a loop around infinity generates the monodromy and fixes the given
Laurent branch, so transitivity forces degree one. In (2) use simple
connectivity. A single-valued algebraic function is rational.
\end{proof}

\section{The first and second equations}\label{sec:threefamilies}
\begin{proposition}[Casale]\label{prop:p1-primitive}
The equation $P_{\rm I}$, given by $u''=6u^2+t$, is transversally primitive.
\end{proposition}
\begin{proof}
A flag on a finite cover would give a nonzero integrable one-form
annihilating $D$ with coefficients algebraic over $\C(t,u,v)$.
This is precisely what \cite[Proposition~2.6]{CasalePI} excludes.
\end{proof}

\begin{proposition}\label{prop:p2-primitive}
For every $\alpha\in\C$, the equation $P_{\rm II}(\alpha)$, given by
$u''=2u^3+tu+\alpha$, is transversally primitive.
\end{proposition}
\begin{proof}
Let $D_\alpha=\partial_t+v\partial_u+(2u^3+tu+\alpha)\partial_v$.
We first prove primitivity for a set of parameters containing $0$,
then use a finite correspondence from $P_{\rm II}(0)$.

\emph{Case $\alpha\notin\tfrac12+\Z$.} The change $q=u$, $p=u'+u^2+t/2$ gives
\[
 q'=p-q^2-t/2,\qquad p'=2pq+\alpha+1/2.
\]
Choose $\varkappa^2=-1/2$ and write $u=\varkappa t^{1/2}+w$. Cancellation of the terms of degree $3/2$ gives
\[
 w=\frac{1}{2t}\Bigl(\alpha+\frac{\varkappa}{4}\,t^{-3/2}-w''+6\varkappa\,t^{1/2}w^2+2w^3\Bigr).
\]
On $t^{-1}\C[[t^{-1/2}]]$ the right-hand side increases the order of the difference of two inputs
by $3/2$. Hence, for each of the two values of $\varkappa$, there is a unique formal solution
\[
 u_0=\varkappa\,t^{1/2}+\frac{\alpha}{2t}+O(t^{-5/2})\in\C((t^{-1/2})).
\]
The leading power is half-integral. Lemma~\ref{lem:algebraic-rational}(2) gives the transcendence
of $u_0$. Since $\alpha\notin\tfrac12+\Z$, the only possible exceptional
solution in \cite[Theorem~2.1(i)--(ii)]{UW} is rational.
Applying \cite[Theorem~2.1(iii)]{UW} and Lemma~\ref{lem:analytic-transfer}(2) to
the polynomial system gives transcendence degree two for
$(q,p)=(u_0,u_0'+u_0^2+t/2)$ over $\C(t)$. Thus $u_0,u_0'$ are algebraically
independent over $\C(t)$.

In the coordinates $X=u-u_0$, $Y=v-u_0'$, the equations become
\[
 X'=Y,\qquad Y'=(t+6u_0^2)X+6u_0X^2+2X^3.
\]
Here $\ell^2=t+6u_0^2=-2t+O(t^{-1/2})$, $A=6u_0$, $B=2$, and $e=0$.
Lemma~\ref{lem:mechanical} gives
\[
 [t^{-1}]\mathcal R=[t^{-1}]\left(-\frac{3}{4\ell^2}
                  +\frac{15u_0^2}{\ell^4}\right)=\frac38-\frac{15}{8}=-\frac32.
\]
Theorem~\ref{prop:resonant} excludes a flag for every $\alpha\notin\tfrac12+\Z$, including $\alpha=0$.

\emph{Case $\alpha\in\tfrac12+\Z$.} The shift $\alpha\mapsto\alpha+1$
is given by
\[
 U=-u-\frac{2\alpha+1}{2u^2+2v+t},\qquad V=D_\alpha(U),
\]
and the opposite shift gives its inverse \cite[32.7.1--2]{DLMF}. At $\alpha=-1/2$
the same map is $(u,v)\mapsto(-u,-v)$. It suffices, by Proposition~\ref{prop:equivtransfer}, to
treat $\alpha=\pm1/2$. Choose $\lambda^3=2$ and $\epsilon=\pm1$. For $P_{\rm II}(0)$ we use
the transformation \cite[32.7.3--4]{DLMF} on the open set $u\ne0$,
\[
 T=-\lambda t,\qquad U=\frac{\epsilon u'}{\lambda u}.
\]
Differentiating with respect to $T$ gives $U_T=\epsilon(U^2+T/2-\lambda u^2)$ and then $U_{TT}=2U^3+TU+\epsilon/2$. Conversely,
\[
 u^2=\lambda^{-1}(U^2-\epsilon U_T+T/2),\qquad u'=\epsilon\lambda Uu.
\]
These identities give a generically finite correspondence. The first case with $\alpha=0$ and Proposition~\ref{prop:equivtransfer} exclude flags for both
signs, hence for every $\alpha\in\tfrac12+\Z$.
\end{proof}

\section{The third equation}\label{sec:p3}
We use the normalization
\begin{equation}\label{eq:p3standard}
 u''=\frac{(u')^2}{u}-\frac{u'}{t}+\frac{\alpha u^2+\beta}{t}+\gamma u^3+\frac{\delta}{u},
\end{equation}
with parameters $(\alpha,\beta,\gamma,\delta)\in\C^4$. In \eqref{eq:p3standard} the usual parameter
regimes are $D_6$ if $\gamma\delta\ne0$, $D_7$ if $\gamma=0$, $\alpha\delta\ne0$ or $\delta=0$,
$\beta\gamma\ne0$, $D_8$ if $\gamma=\delta=0$, $\alpha\beta\ne0$, and quadrature if
$\beta=\delta=0$ or $\alpha=\gamma=0$ (cf. \cite{FN,OKSO}). These exhaust the scalar parameter
space.

We give the rational first integrals in the scalar normalization
\eqref{eq:p3standard} (see \cite[p.~5]{AVT} and \cite[32.9.6]{DLMF}).
\begin{proposition}[Quadrature]\label{prop:p3-quadrature}
Let $(\alpha,\beta,\gamma,\delta)\in\C^4$. If $\beta=\delta=0$ or $\alpha=\gamma=0$, the equation $P_{\rm III}(\alpha,\beta,\gamma,\delta)$
admits a flag on its phase space, defined by the differential of a nonconstant rational first
integral.
\end{proposition}
\begin{proof}
When $\beta=\delta=0$ put $z=tu$, $w=1+tu'/u$. Direct differentiation gives $tD(z)=wz$,
$tD(w)=\alpha z+\gamma z^2$. Thus a first integral is, up to an additive constant,
\[
 J_1=\left(\frac{tu'}{u}\right)^2+\frac{2tu'}{u}-2\alpha tu-\gamma t^2u^2.
\]
The inversion $u\mapsto1/u$ takes the parameters to $(-\beta,-\alpha,-\delta,-\gamma)$. It gives, when $\alpha=\gamma=0$,
\[
 J_2=\left(\frac{tu'}{u}\right)^2-\frac{2tu'}{u}+\frac{2\beta t}{u}+\frac{\delta t^2}{u^2}.
\]
Both functions are nonconstant and their differentials define the required flags.
\end{proof}

\Needspace{16\baselineskip}
\subsection{An obstruction at an algebraic solution}\label{sec:criterion}
The following form of Theorem~\ref{thm:homogeneous} applies both to a constant solution of type
$D_6$ and to an algebraic solution of type $D_7$.

\begin{proposition}[A criterion along an algebraic solution]\label{thm:quadratic-cubic}
Let $D$ be a rational vector field on a smooth irreducible complex algebraic
threefold, regular at the generic point of an invariant irreducible curve $C$.
Let $t$ be a rational function regular there, nonconstant on $C$, with $D(t)=1$.
In formal transverse coordinates $z=(x,y)$ over $k=\C(C)$, with derivative
extending $d/dt$, suppose that the phase equations are
\[
 x'=\frac yt,\qquad y'=(at+c)x+(bt+d)x^m+O(|z|^{m+1}),
\]
where $m\in\{2,3\}$, $a,b,c,d\in\C$, $a\ne0$ and $(b,d)\ne(0,0)$. If
\[
 c/\sqrt a\notin 2\Z+1,
\]
then $D$ admits no flag on any finite algebraic cover. The condition is independent of the choice of square root.
\end{proposition}
All derivatives in the criterion refer to the indicated time. After a change of independent
variable the coefficients are computed for the new derivation.

\begin{lemma}[A residue test for the linear equation]\label{lem:linear-residue}
Let $a\in\C^*$ and $c\in\C$. If
\[
 \frac{c}{2\lambda}-\frac12\notin\Z_{\ge0}\qquad\text{for each }\lambda^2=a,
\]
then the system $x'=y/t$, $y'=(at+c)x$, equivalently
$x''+x'/t=(a+c/t)x$, has no invariant line over any finite algebraic
extension of $\C(t)$.
\end{lemma}
\begin{proof}
The direction $x=0$ is not invariant. Every invariant algebraic line would therefore give an
algebraic solution $r=x'/x$ of $r'+r^2+r/t=a+c/t$. In a Puiseux expansion at infinity, a growing
term would leave $r^2$ unbalanced and a decaying term would leave $a$ unbalanced. Thus
$r\sim\lambda$, $\lambda^2=a$. The coefficient $-2r-1/t$ tends to $-2\lambda\ne0$, so
Lemma~\ref{lem:riccati-infty} makes $r$ rational.

At a nonzero finite pole the Riccati equation forces a simple pole of residue one. A pole at zero
of order greater than one is impossible by comparing the square term with the derivative. A simple
pole of residue $m\ne0$ would give $m^2=0$ at order $t^{-2}$. Hence there is no pole at zero. At
infinity the rational function must have the form $r=\lambda+\eta/t+O(t^{-2})$ with $\lambda^2=a$
and $2\lambda\eta+\lambda=c$. The sum of its finite residues is $\eta=c/(2\lambda)-1/2$, a
nonnegative integer, contrary to the hypothesis.
\end{proof}

This residue argument gives an elementary proof of the part of the Whittaker
solvability criterion needed here (cf. \cite{MartinetRamis}).
\begin{proof}[Proof of Proposition~\ref{thm:quadratic-cubic}]
The arithmetic hypothesis ensures that $c/(2\lambda)-1/2\notin\Z_{\ge0}$ for either square root
$\lambda$ of $a$. By Lemma~\ref{lem:linear-residue}, the linear system
$x'=y/t$, $y'=(at+c)x$ admits no invariant line over a finite extension
of $\C(t)$, hence none over a finite extension of $k$ since $[k:\C(t)]<\infty$. By
Theorem~\ref{thm:homogeneous}, with $B_m=(0,(bt+d)x^m)^T$ and $\tr A=0$, the existence of a flag
would give a homogeneous polynomial $W$ of degree $m+1$ satisfying
\[
 \left(\partial_t+\frac yt\partial_x+(at+c)x\partial_y\right)W
 =(m-1)(bt+d)x^{m+1}.
\]
Apply $[k:\C(t)]^{-1}\operatorname{Tr}_{k/\C(t)}$ to the coefficients of $W$.
By Lemma~\ref{lem:poles-conjugation}(1) this operation commutes with differentiation. Since all coefficients of the operator
and the right-hand side belong to $\C(t)[x,y]$, we may take $W\in\C(t)[x,y]_{m+1}$.

At a finite nonzero time, a pole of any coefficient of $W$ of maximal order would produce a pole of
strictly greater order by differentiation. At zero a pole of order $r>0$ would give $y\partial_x
W_{-r}=rW_{-r}$ for its nonzero leading homogeneous coefficient. The left-hand operation lowers the
degree in $x$, so a nonzero polynomial cannot satisfy this identity. Thus the coefficients are
polynomials in $t$.

Put $y=tv$ and $\widetilde W(t,x,v)=W(t,x,tv)$. Then
\begin{equation}\label{eq:B-transformed}
 \left(\partial_t+L+t^{-1}M\right)\widetilde W=(m-1)(bt+d)x^{m+1},
 \qquad L=v\partial_x+ax\partial_v,\quad M=(cx-v)\partial_v.
\end{equation}
The coefficient of $x^{m+1-j}v^j$ is divisible by $t^j$. Let $n$ be the largest degree in $t$ of
the coefficients of $\widetilde W$ and suppose $n>1$. Use the variables $\xi=v+\sqrt a\,x$,
$\eta=v-\sqrt a\,x$. Then
\[
 L=\sqrt a(\xi\partial_\xi-\eta\partial_\eta),\qquad
 L(\xi^i\eta^j)=\sqrt a(i-j)\xi^i\eta^j.
\]
Comparison of degree $n$ in \eqref{eq:B-transformed} gives $LW_n=0$. If $m=2$, no monomial of
degree three has $i=j$, a contradiction. If $m=3$, the only quartic with this property is a
multiple of $\xi^2\eta^2=(v^2-ax^2)^2$. Its $v^4$ coefficient is nonzero, hence $n\ge4$ by
divisibility. The coefficient of $t^{n-1}$ satisfies
\[
 LW_{n-1}+nW_n+MW_n=0.
\]
Now compare just the coefficient of $\xi^2\eta^2$. The term $LW_{n-1}$ contributes zero. From
$v=(\xi+\eta)/2$, $x=(\xi-\eta)/(2\sqrt a)$ and $\partial_v=\partial_\xi+\partial_\eta$, the
coefficient of $\xi^2\eta^2$ in $M(\xi^2\eta^2)$ is $-2$. Thus $(n-2)W_n=0$, a contradiction.
Consequently $n\le1$ in both cases.

Divisibility now gives $\widetilde W=(A_0+A_1t)x^{m+1}+C_1tx^mv$. Substituting in \eqref{eq:B-transformed} gives
\[
 \begin{aligned}
 A_1x^{m+1}+(m+1)(A_0+A_1t)x^mv
 &+mC_1t x^{m-1}v^2\\
 &+C_1(at+c)x^{m+1}=(m-1)(bt+d)x^{m+1}.
 \end{aligned}
\]
Comparison of the $x^{m-1}v^2$ and $x^mv$ coefficients yields $C_1=A_0=A_1=0$, contrary to
$(b,d)\ne(0,0)$. This proves the proposition.
\end{proof}

\subsection{\texorpdfstring{Algebraic and Riccati solutions of type $D_6$}{Algebraic and Riccati solutions of type D6}}\label{sec:p3-d6}
Nonzero constant changes of $u$ and $t$ normalize $(\gamma,\delta)$ to $(1,-1)$. We first consider
a family through the constant solution $u=1$.

\begin{lemma}[The family through the solution $u=1$]\label{lem:p3-family-B}
For every $\mu\in\C\setminus\Z$, the equation
\[
 P_{\rm III}(2\mu-1,-2\mu+1,1,-1)
\]
is transversally primitive.
\end{lemma}
\begin{proof}
Put $\alpha=2\mu-1$, $\beta=-\alpha$, $\gamma=1$ and $\delta=-1$. The curve $C=\{u=1,\ u'=0\}$ is
invariant because the right-hand side of \eqref{eq:p3standard} vanishes there. Along $C$ use the
transverse Taylor coordinates $u=\exp(x)$ and $y=t x'$, obtained by taking the Taylor series of the
logarithm at $u=1$. Direct substitution in \eqref{eq:p3standard} gives
\[
 x'=y/t,\qquad y'=\alpha(e^x-e^{-x})+t(e^{2x}-e^{-2x}).
\]
The linear term of the second equation is $(4t+2\alpha)x$ and its first nonlinear term is
$(8t/3+\alpha/3)x^3$. In Proposition~\ref{thm:quadratic-cubic} take $m=3$, $a=4$, $c=2\alpha$,
$b=8/3$ and $d=\alpha/3$. With $\sqrt a=2$ the arithmetic condition is precisely
$\alpha=2\mu-1\notin 2\Z+1$, or $\mu\notin\Z$. Proposition~\ref{thm:quadratic-cubic} therefore excludes flags. This gives a direct
obstruction for the parameter family studied in \cite[Proposition~17]{CW}, without computing higher
variational groups.
\end{proof}

\begin{lemma}[The family with Riccati solutions]\label{lem:p3-family-C}
For every $c\in\C$ with $2c\notin2\Z+1$, the equation
\[
 P_{\rm III}(4c,4(c+1),4,-4)
\]
is transversally primitive.
\end{lemma}
\begin{proof}
Denote the Hamiltonian time by $T$ and the scalar time by $t$. Take the Hamiltonian
\[
 \mathcal H=\frac{q^2p^2-q^2p-cqp+Tp}{T},
\]
which is the specialization $\eta_\infty=\eta_0=1$, $\theta_0=c$, $\theta_\infty=-c$ of
\cite[\S32.6(iv), formulas 32.6.24--27]{DLMF}. The equations are
\[
 Tq'=2q^2p-q^2-cq+T,\qquad Tp'=-2qp^2+2qp+cp.
\]
Eliminating $p=(Tq'+q^2+cq-T)/(2q^2)$ gives
\[
 q''=\frac{(q')^2}{q}-\frac{q'}{T}+\frac{q^3+cq^2}{T^2}+
 \frac{c+1}{T}-\frac1q.
\]
The change $T=t^2$, $q=tu(t)$ gives \eqref{eq:p3standard} with the parameters in the statement. The
map is generically finite, so Proposition~\ref{prop:equivtransfer} applies. On the invariant hypersurface
$p=0$, the restricted equation has
\[
 R(T,q)=\frac{-q^2-cq+T}{T},\qquad S(T,q)=\frac{2q^2}{T}.
\]
We verify the absence of an algebraic solution of $q'=R$. Make the time change $T=\sigma^2$,
$q=\sigma z$. The resulting Riccati equation is
\[
 z_\sigma=2(1-z^2)-\frac{2c+1}{\sigma}z.
\]
Any algebraic solution has a Puiseux expansion with $z\sim\epsilon$, $\epsilon=\pm1$, since a
leading pole or a vanishing leading term is incompatible with $2(1-z^2)$. The coefficient
$-4z-(2c+1)/\sigma$ tends to $-4\epsilon\ne0$. By Lemma~\ref{lem:riccati-infty} the solution is
rational.

Each finite nonzero pole has residue $1/2$. At zero a pole, if present, is simple of residue $-c$.
At infinity the coefficient of $\sigma^{-1}$ in $z$ is $-(2c+1)/4$, by substitution in the
equation. If there are $n$ nonzero finite poles, their residues and that at zero therefore give
$2c=-2n-1$ or $2c=2n+1$. Both contradict $2c\notin2\Z+1$.

By Corollary~\ref{prop:ham-riccati}, applied to the corresponding system with $S=2q^2/T$, it
suffices to exclude a polynomial in $q$ of degree at most four satisfying
\[
 \left(T\partial_T+(-q^2-cq+T)\partial_q+4q+2c\right)H=2q^2.
\]
Writing $H=\sum_{j=0}^4h_j(T)q^j$ gives the system
\[
 Th_j'+(2-j)c h_j+(5-j)h_{j-1}+T(j+1)h_{j+1}=2\delta_{j2},
\]
where $h_{-1}=h_5=0$. Let $h=h_4$. The top equations yield
\[
 h_3=2ch-Th',\quad 2h_2=-Th_3'+ch_3-4Th,
 \quad 3h_1=2-Th_2'-3Th_3,
 \quad 4h_0=-Th_1'-ch_1-2Th_2.
\]
The remaining equation is $Th_0'+2ch_0+Th_1=0$. For $h=0$ the recurrence gives $h_1=2/3$,
$h_0=-c/6$, and its left side is $2T/3-c^2/3$. If $h\ne0$, write $h=aT^d+O(T^{d-1})$ at infinity.
After subtraction of this particular contribution, the four coefficients $h_3,h_2,h_1,h_0$ have
degrees at most $d,d+1,d+1,d+2$. At these degrees their coefficients, in order, are
\[
 (2c-d)a,\qquad -2a,\qquad (5d+2-6c)a/3,\qquad a .
\]
The homogeneous contribution to the remaining equation therefore has degree at most $d+2$ and
coefficient $8(d+1)a/3$ there. For $d\ge0$ this term dominates $2T/3$. For $d=-1$ its coefficient
vanishes and only bounded terms remain. For $d\le-2$ the homogeneous contribution is again bounded.
None of the three cases can cancel $2T/3$, which proves the lemma.
\end{proof}
For the classical classification and variational calculations see \cite{AVT,CW,OKSO,UWIII}.

\smallskip
\noindent\emph{The folding transformation.}\label{sec:folding-extension}
To treat the intersection of two parameter families, we relate the third
equation to the fifth. We use the Hamiltonians
of Tsuda--Okamoto--Sakai \cite[(4.1)--(4.3) and (5.1)--(5.3) of the preprint]{TOS}. For $P_{\rm V}$ with $\delta=-1/2$
they give
\begin{equation}\label{eq:pv-general-ham}
 t\mathcal H_{\rm V}=q(q-1)p(p+t)-(r_1+r_3)qp+r_1p+r_2tq,
 \qquad \sum_{i=0}^3r_i=1.
\end{equation}
The parameters $r_i$ are the root parameters (denoted $\alpha_i$ in \cite{TOS}). With
$q'=\partial_p\mathcal H_{\rm V}$, $p'=-\partial_q\mathcal H_{\rm V}$, the scalar variable
$u=1-1/q$ satisfies \eqref{eq:p5standard} with
\[
 (\alpha,\beta,\gamma,\delta)=(r_1^2/2,-r_3^2/2,r_0-r_2,-1/2).
\]
Indeed, $2q(q-1)p=tq'-tq(q-1)+(r_1+r_3)q-r_1$. Eliminating $p$ gives the scalar equation. This
is a birational identification on the generic phase space. The Hamiltonian of $P_{\rm III}$ is
\[
 T\mathcal H_{\rm III}=q^2p^2-\{q^2-(a_1+b_1)q-T\}p-a_1q.
\]
The scalar equation for $u=q/\tau$, $T=\tau^2$, has parameters
\[
 (4(a_1-b_1),4(1-a_1-b_1),4,-4).
\]
Rescaling time by $t=2\tau$ gives the parameters
$(\alpha,\beta,\gamma,\delta)=(2(a_1-b_1),2(1-a_1-b_1),1,-1)$.
In this normalization put
\[
 s=\frac{\alpha+\beta}{4}=\frac12-b_1,\qquad
 d=\frac{\alpha-\beta}{4}=a_1-\frac12.
\]
In the following transformation we keep the Hamiltonian time $T$ on the source
and use $t$ for the time of the target system.
\begin{lemma}[The mixed intersections]\label{lem:p3-folding}
The equation $P_{\rm III}(1,1,1,-1)$ is transversally primitive.
\end{lemma}
\begin{proof}
For $a_1=1/2$ and $b_1=\varepsilon$, the folding map
$\psi^{[2]}$ from $P_{\rm III}(D_6)$ to $P_{\rm V}$ in \cite[p.~16 of the preprint]{TOS}
has target \eqref{eq:pv-general-ham} with root parameters
$(1-\varepsilon,0,\varepsilon,0)$. After adjoining $\sqrt T$, the map is
\[
 Q=\tfrac12+\tfrac{i}{4}(q/\sqrt T-\sqrt T/q),\quad
P=\frac{-4i(2(p-1)q+\varepsilon)}{q/\sqrt T+\sqrt T/q},\quad t=-8i\sqrt T.
\]
At fixed $T$ the Jacobian $\partial(Q,P)/\partial(q,p)$ equals $2$. Indeed $Q_q=(i/4q)(q/\sqrt
T+\sqrt T/q)$ and $P_p=-8iq/(q/\sqrt T+\sqrt T/q)$. Given $Q$, the ratio $q/\sqrt T$ satisfies a
quadratic equation, and then $P$ determines $p$. The map is therefore generically finite at
$\varepsilon=0$ as well. Differentiating the two coordinates gives
\[
 D_{\rm III}Q=\frac{dt}{dT}\partial_P\mathcal H_{\rm V},\qquad
 D_{\rm III}P=-\frac{dt}{dT}\partial_Q\mathcal H_{\rm V},
 \qquad \frac{dt}{dT}=-\frac{4i}{\sqrt T}.
\]
At $\varepsilon=0$ the source has normalized scalar parameters $(1,1,1,-1)$ and the target Hamiltonian is $Q(Q-1)(P+P^2/t)$.
Proposition~\ref{prop:split-riccati}, with $R(Q)=Q(Q-1)$ and $\chi=1/t$, excludes a flag for this
system. Proposition~\ref{prop:equivtransfer} gives the same conclusion at $(s,d)=(1/2,0)$.
\end{proof}

\begin{proposition}[Type $D_6$ with a half-integral parameter]\label{prop:p3-special}
Let $\alpha,\beta\in\C$ and put $s=(\alpha+\beta)/4$ and $d=(\alpha-\beta)/4$.
The equation $P_{\rm III}(\alpha,\beta,1,-1)$ is transversally primitive whenever $s\in\tfrac12\Z$
or $d\in\tfrac12\Z$. This conclusion also holds for the equivalent equations obtained by nonzero
constant scalings of time and of the dependent variable.
\end{proposition}
\begin{proof}
The B\"acklund shifts
$(\alpha,\beta)\mapsto(\alpha+2,\beta\pm2)$ give the two unit translations in $(s,d)$
\cite[32.7.10--14]{DLMF}. They are birational on the phase space. In the order of formulas
32.7.11--14, the exceptional factors vanish at $\alpha+\beta=-2$, $\alpha-\beta=2$,
$\alpha-\beta=-2$ and $\alpha+\beta=2$, respectively. There the transformations reduce to
$1/u,-1/u,-1/u,1/u$, so these parameter values are also included. Inversion, changes of sign and
$u(t)=i\,w(it)$ allow sign changes and interchange of $s,d$.

Up to these symmetries there are three cases. If one coordinate is integral and the other is
outside $\tfrac12+\Z$, translate the first to zero. The resulting pair $(0,\mu-1/2)$ has
$\mu\notin\Z$ and is covered by Lemma~\ref{lem:p3-family-B}. If one coordinate is in $\tfrac12+\Z$
and the other is outside $\Z$, use the pair $(c+1/2,-1/2)$ from Lemma~\ref{lem:p3-family-C}. Its
admissibility condition is exactly $c+1/2\notin\Z$. Finally, an integral coordinate paired with a
strictly half-integral one reduces to $(1/2,0)$, covered by Lemma~\ref{lem:p3-folding}.
Proposition~\ref{prop:equivtransfer} transports the conclusion in every case.
\end{proof}

\subsection{\texorpdfstring{Algebraic solutions of types $D_8$ and $D_7$}{Algebraic solutions of types D8 and D7}}\label{sec:p3-d7d8}
\begin{proposition}[Type $D_8$]\label{prop:p3-d8}
The equation $P_{\rm III}(\alpha,\beta,0,0)$ is transversally primitive for every $\alpha,\beta\in\C^*$ (type $D_8$).
\end{proposition}
\begin{proof}
The finite substitution $t=\sigma^2$, $u=z^2$ gives
\[
 z_{\sigma\sigma}=\frac{z_\sigma^2}{z}-\frac{z_\sigma}{\sigma}+2\alpha z^3+\frac{2\beta}{z}.
\]
With $z(\sigma)=c y(k\sigma)$, $c^4=-\beta/\alpha$, $k^2=2\alpha c^2$, this is the case
$(0,0,1,-1)$ of Lemma~\ref{lem:p3-family-B}, namely $\mu=1/2$. Proposition~\ref{prop:equivtransfer}
excludes flags for the original equation. The nondegenerate changes used here are algebraic and
dominant on the phase spaces.
\end{proof}

\begin{proposition}[Type $D_7$ with algebraic solutions]\label{prop:p3-d7}
Let $\alpha,\delta\in\C$. The equation $P_{\rm III}(\alpha,0,0,\delta)$ is transversally primitive whenever
$\alpha\delta\ne0$. The same holds for its image under inversion $u\mapsto1/u$ and for all their
birational B\"acklund transforms. In particular, $P_{\rm III}(1,2n,0,-1)$ is transversally
primitive for every $n\in\Z$.
\end{proposition}
Proposition~\ref{thm:quadratic-cubic} applies to the standard algebraic solution of type $D_7$. The
corresponding first variational equation is given in \cite[p.~7, case~5.5]{AVT} for $y=t^{1/3}$.
\begin{proof}
Suppose $\beta=\gamma=0$ and $\alpha\delta\ne0$. Choose $c_0^3=-\delta/\alpha$. Then $u=c_0t^{1/3}$
solves \eqref{eq:p3standard}, and its lift $u'=c_0t^{-2/3}/3$ defines an invariant algebraic curve.
Pass to a finite time extension and put $\sigma=t^{2/3}$ and $u=c_0t^{1/3}\exp(x)$, $y=\sigma
x_\sigma$. Here $x=\log(u/(c_0t^{1/3}))$ is used only as a formal coordinate along the algebraic
solution, over the function field of the time extension. Using $(\log u)''=u''/u-(u'/u)^2$ and the indicated change of independent variable gives
\[
 x_{\sigma\sigma}+\sigma^{-1}x_\sigma=\kappa(e^x-e^{-2x}),\qquad \kappa=9\alpha c_0/4.
\]
Consequently the linear and quadratic terms are $(y/\sigma,a\sigma x)$ and $(0,b\sigma x^2)$, where
$a=3\kappa$ and $b=-3\kappa/2$ are nonzero. Proposition~\ref{thm:quadratic-cubic} applies with
$m=2$ and with both constant coefficients $c,d$ of its linear and nonlinear terms equal to zero. It
excludes flags, including after the finite time extension used for these formal coordinates. The
inversion $u\mapsto1/u$ gives the complementary family, and birational B\"acklund transformations
transport the exclusion by Proposition~\ref{prop:equivtransfer}. In the standard normalization $(\alpha,\gamma,\delta)=(1,0,-1)$ the shifts
$\beta\mapsto\beta\pm2$ are \cite[32.7.15--17]{DLMF}. The two formulas are inverse at the
generic point, and their velocity coefficients are $\pm t/u^2$, which never vanish identically.
This gives the family $\beta=2n$. The algebraic solutions and their construction by B\"acklund
transformations are classical (see Buckingham and Miller \cite[\S1.1]{BM}
and the references therein).
\end{proof}

\subsection{\texorpdfstring{Formal solutions of types $D_6$ and $D_7$}{Formal solutions of types D6 and D7}}\label{sec:p3-formal}
\begin{proposition}\label{prop:p3-primitive}
Let $(\alpha,\beta,\gamma,\delta)\in\C^4$. If $(\alpha,\gamma)\ne(0,0)$
and $(\beta,\delta)\ne(0,0)$, then $P_{\rm III}(\alpha,\beta,\gamma,\delta)$
is transversally primitive.
\end{proposition}
\begin{proof}
If $\gamma=\delta=0$, then $\alpha\beta\ne0$ and Proposition~\ref{prop:p3-d8}
applies. Otherwise, in \eqref{eq:p3standard} the substitution
$t=k\tau$, $u=cw$ with $k,c\in\C^*$ sends the parameters to
\[
 (A\alpha,B\beta,A^2\gamma,B^2\delta),\qquad A=kc,\quad B=k/c.
\]
We can prescribe $A,B\in\C^*$ independently by choosing $k^2=AB$, $c=A/k$.
Inversion $u\mapsto1/u$ sends the parameters to $(-\beta,-\alpha,-\delta,-\gamma)$.
Both changes preserve transversal primitivity by Proposition~\ref{prop:equivtransfer}.

If $\gamma\delta\ne0$, normalize $(\gamma,\delta)=(1,-1)$ and put
$s_0=(\alpha+\beta)/4$, $d_0=(\alpha-\beta)/4$ in the new parameters.
Proposition~\ref{prop:p3-special} applies if either number lies in
$\tfrac12\Z$. If exactly one of $\gamma,\delta$ vanishes, use inversion
if necessary to obtain $\gamma=0$ and $\alpha\delta\ne0$. Normalize
$(\alpha,\gamma,\delta)=(1,0,-1)$. Proposition~\ref{prop:p3-d7} applies if
the new $\beta$ belongs to $2\Z$. It remains to treat
\[
 \begin{array}{lll}
 D_6 & (\gamma,\delta)=(1,-1), & s_0,d_0\notin\tfrac12\Z,\\
 D_7 & (\alpha,\gamma,\delta)=(1,0,-1), & \beta\notin2\Z .
 \end{array}
\]

\emph{Hamiltonian coordinates.}
For $D_6$ we use the system $S(\mathbf v)$ of \cite[p.~1]{UWIII},
\[
 Tq'=2q^2p-q^2+v_1q+T,\qquad
 Tp'=-2qp^2+2qp-v_1p+(v_1+v_2)/2.
\]
Comparing with \cite[(5.1)--(5.3) of the preprint]{TOS} gives $(v_1,v_2)=(a_1+b_1,a_1-b_1)$, with $a_1=d_0+1/2$ and $b_1=1/2-s_0$. Hence
\[
 v_1+v_2=2d_0+1,\qquad v_1-v_2=1-2s_0.
\]
Both numbers lie outside $2\Z$, so the exceptional families in
\cite[Theorem~1.2(i)--(ii)]{UWIII} do not occur.

For $D_7$ the system with Hamiltonian $T\mathcal H=q^2p^2+(\nu q+T)p+q$
has no nonzero proper invariant principal ideal in $\C(T)[q,p]$ for any
$\nu$ by \cite[equation~(68) and Proposition~17]{OKSO}. Eliminating $p$ from $Tq'=2q^2p+\nu q+T$,
$Tp'=-2qp^2-\nu p-1$ gives
\[
 q''=\frac{(q')^2}{q}-\frac{q'}{T}-\frac{2q^2}{T^2}+\frac{1-\nu}{T}-\frac1q.
\]
Putting $T=\tau^2$, $q=\tau u$ gives $P_{\rm III}(-8,4(1-\nu),0,-4)$. The rescaling
$u(\tau)=(i/2)w(-4i\tau)$ gives $P_{\rm III}(1,\beta,0,-1)$ with $\beta=2(1-\nu)$. Thus
$\beta\notin2\Z$ means $\nu\notin\Z$.

\emph{Construction of the branches.}
Both formal solutions come from an equation of the form
\[
 v_{ss}+s^{-1}v_s=f(v)+s^{-1}g(v).
\]
For $D_6$ set $u=e^v$, $s=t$. Then $f=e^{2v}-e^{-2v}$ and $g=\alpha e^v+\beta e^{-v}$. For $D_7$
set $u=t^{1/3}e^v$, $s=t^{2/3}$. Then $f=\kappa(e^v-e^{-2v})$ and $g=\kappa\beta e^{-v}$ with
$\kappa=9/4$. In both cases $f(0)=0$, $f'(0)\ne0$. Substitute $v=\sum_{j\ge1}h_js^{-j}$. At order $s^{-1}$ the equation is
$f'(0)h_1+g(0)=0$. More generally, the coefficient of $s^{-j}$ of the left-hand side
involves only coefficients of index less than $j$, because the two differential terms
increase the order by two. The coefficient on the right is $f'(0)h_j$ plus an expression
in the preceding coefficients. Since $f'(0)\ne0$, the coefficient $h_j$ is determined
uniquely at each step. Denote the resulting series by $h$ and the corresponding scalar solution by $u_h$. In formal coordinates centred at this solution the logarithm
means the invertible formal coordinate $v-h=\log(u/u_h)$.

\emph{Transcendence.}
For $D_6$ we have $u_h=1-s_0/t+O(t^{-2})$. If algebraic, $u_h$ is rational by
Lemma~\ref{lem:algebraic-rational}(1). At a finite nonzero pole, the logarithmic equation for $u_h$
forces a simple pole of residue $\pm1$. The same holds for $1/u_h$ by inversion. Choose $u_h\,dt$
if $u_h$ is regular at zero, and $dt/u_h$ otherwise. All finite residues of the chosen form are
integers, and its residue at infinity is $s_0$ or $-s_0$. This would give $s_0\in\Z$, a
contradiction.

For $D_7$, an algebraic $u_h$ would give an algebraic solution
of the Hamiltonian system \cite[(68)]{OKSO} with parameter
$\alpha_1=\nu=1-\beta/2$. Indeed, the change of time is algebraic,
$q$ is nonzero on the chosen branch and $p=(Tq'-\nu q-T)/(2q^2)$.
There is at most one algebraic solution up to conjugacy. To see this, write
\[
 T\frac{d}{dT}\left(\frac{Tq'}q\right)
 =-2q+(1-\nu)\frac{T}{q}-\frac{T^2}{q^2}.
\]
For a Puiseux branch at infinity the left side tends to zero. Balancing
the dominant terms forces $q\sim aT^{2/3}$ with $a^3=-1/2$. Each leading
term determines at most one branch. Indeed, a first relative difference
$cT^{-d}$, $d>0$, between two branches would give a difference
$-6acT^{2/3-d}$ to leading order on the right and $O(T^{-d})$ on the
left. The three leading terms are permuted transitively around infinity.
Thus \cite[Proposition~22]{OKSO} forces $\nu\in\Z$, contrary to
$\beta\notin2\Z$.

In both types $u_h$ is therefore transcendental. In the polynomial
Hamiltonian coordinates, $q=\tau u$ before rescaling and the first
Hamiltonian equation recovers $p$ from $q,q'$ since $q\ne0$ on this branch.
For $D_6$, \cite[Theorem~1.2(iii)]{UWIII} and Lemma~\ref{lem:analytic-transfer}(2)
give transcendence degree two for $q,p$ over $\C(T)$. For $D_7$ use
\cite[Proposition~17]{OKSO} and Lemma~\ref{lem:analytic-transfer}(1).
Multiplying the derivation by $T$ does not change the invariant ideals
over $\C(T)$. The algebraic changes of time and the constant rescalings
preserve this degree. In particular, we may apply
Lemma~\ref{lem:generic-point} in the original phase variables before taking
the formal logarithm.

\emph{The residue obstruction.}
In the translated variables $z=v-h$, $p=s(v_s-h_s)$ the equations are
\[
 z'=p/s,\qquad p'=s\bigl(f(h+z)-f(h)\bigr)+g(h+z)-g(h),
\]
where the prime now means $d/ds$. Set $z=s^{-1/2}Q$, $p=s^{1/2}P$. Then
\[
 Q'=P+\frac{Q}{2s},\qquad
 P'=\ell^2 Q-\frac{P}{2s}+A(s)Q^2+B(s)Q^3+O(Q^4),
\]
where
\[
 \ell^2=f'(h)+s^{-1}g'(h),\quad
 A(s)=\frac{f''(h)+s^{-1}g''(h)}{2\sqrt{s}},\quad
 B(s)=\frac{f^{(3)}(h)+s^{-1}g^{(3)}(h)}{6s}.
\]
Since $h=O(s^{-1})$, we have $\ell^2\sim f'(0)\ne0$,
$A=O(s^{-1/2})$ and $B=O(s^{-1})$. Thus Lemma~\ref{lem:mechanical}
applies with $e=1/(2s)$ and $r=0$, giving
\begin{equation}\label{eq:third-residue}
 [s^{-1}]\mathcal R=-\frac{f^{(3)}(0)}{16 f'(0)}
                      +\frac{5 f''(0)^2}{48 f'(0)^2}.
\end{equation}
In \eqref{eq:third-residue} the derivatives for $D_6$ are $(f'(0),f''(0),f^{(3)}(0))=(4,0,16)$, giving
$-1/4$. For $D_7$ they are $(3\kappa,-3\kappa,9\kappa)$, giving $-1/12$.
Both coefficients are nonzero. Theorem~\ref{prop:resonant}, in the form
\eqref{eq:resonance-final}, excludes a flag for both normalized equations.
Proposition~\ref{prop:equivtransfer} carries this conclusion back to the
original parameters.
\end{proof}

\section{The fourth equation}\label{sec:p4}

We write $P_{\rm IV}(a_0,b_0)$ for
\[
 u''=\frac{(u')^2}{2u}+\frac32u^3+4tu^2+2(t^2-a_0)u+\frac{b_0}{u}.
\]
Use the symmetric parameters $\eta_0+\eta_1+\eta_2=1$, with $a_0=\eta_0-\eta_2$, $b_0=-2\eta_1^2$. The symmetric system is
\[
 f_i'=f_i(f_{i+1}-f_{i+2})+2\eta_i,\qquad
 f_0+f_1+f_2=2t
\]
with indices modulo three. Eliminating $f_0,f_2$ gives the scalar equation for $u=-f_1$.

\subsection{An integral symmetric parameter}
\begin{proposition}\label{prop:p4-special}
Let $\eta_0,\eta_1,\eta_2\in\C$ have sum one. If at least one $\eta_i$
is integral, then $P_{\rm IV}(\eta_0-\eta_2,-2\eta_1^2)$ is transversally
primitive. These triples are precisely the birational B\"acklund transforms
of $(1-c,c,0)$, $c\in\C$, corresponding to $P_{\rm IV}(1-c,-2c^2)$.
\end{proposition}
\begin{proof}
We first reduce the parameters. The reflection $s_i$ negates $\eta_i$ and adds
its old value to each of the other coordinates. We take
$\pi(A,B,C)=(B,C,A)$ and compose from right to left. These symmetries act by
birational transformations by \cite[Theorem~2.1 of the preprint]{NY}.
Indeed, to obtain the normalization in \cite[(1.11)--(1.12) of the preprint]{NY},
choose $\lambda^2=-2/3$ and put $\xi=\lambda t$,
$g_i(\xi)=-f_i(t)/\lambda$. Then
\[
 \frac{dg_i}{d\xi}+g_i(g_{i+1}-g_{i+2})=3\eta_i,\qquad
 g_0+g_1+g_2=3\xi .
\]
The parameter action on $3\eta_i$ induces the stated action on $\eta_i$.
Since $A+B+C=1$,
\[
 s_2s_0(A,B,C)=(C,A+1,B-1),\qquad
 \pi s_2s_0(A,B,C)=(A+1,B-1,C).
\]
The cyclic conjugates of this translation generate all integral translations of
sum zero. Each reflection preserves the number of integral coordinates, since
the sum of any two is one minus the third. With one integral coordinate we may
therefore take $\eta=(1-c,c,0)$ with $c\notin\Z$. With two integral coordinates
all three are integral and we may take $\eta=(1,0,0)$. Proposition~\ref{prop:equivtransfer} reduces the proof to these representatives.

\emph{One integral parameter.} For $\eta=(1-c,c,0)$ with $c\notin\Z$ put $q=-f_1$, $p=f_2$. Then $q'=q(2p-q-2t)-2c$ and $p'=p(2q-p+2t)$. The first
equation recovers $p$ at the generic point from $q,q'$. Set $x=q+t$. On the invariant hypersurface
$p=0$ the equation is $x'=R$, and the coefficient of $p$ in $x'$ is $S$, with
\[
 R(t,x)=t^2+1-2c-x^2,\qquad S(t,x)=2(x-t).
\]
Write $a=t^2+1-2c$. If $x'=a-x^2$ had an algebraic solution, it would be rational, since the
projectivization of $y''=ay$ has no finite branch point. Each finite pole is simple of residue one.
At infinity the polynomial part is $\epsilon t$, $\epsilon=\pm1$, by comparison in $x'+x^2=a$.
Hence $x=\epsilon t+P'/P$ with $P$ a polynomial of degree $n\ge0$. The constant term at infinity
gives $1-2c=\epsilon(2n+1)$, contrary to $c\notin\Z$.

The Hamiltonian in $(x,p)$ is $R(t,x)p+(x-t)p^2$. If a flag existed,
Corollary~\ref{prop:ham-riccati} would give $H=\sum_{j=0}^4 h_j(t)x^j$ satisfying
\[
 (\partial_t+(a-x^2)\partial_x+4x)H=2(x-t).
\]
All $h_j$ are polynomials in $t$, since differentiation of a coefficient
with a finite pole of maximal order would give an uncancelled higher pole.
Set $h=h_4$. Comparison of coefficients, from $x^4$ down to $x$, gives
\[
 h_3=-h',\quad h_2=h''/2-2ah,\quad
 3h_1=-h_2'-3ah_3,\quad 4h_0=2-h_1'-2ah_2 .
\]
The last equation is $h_0'+ah_1=-2t$. If $h=0$ its left side vanishes.
If $h\sim Ct^n$ with $n\ge0$, then $h_2\sim-2Ct^{n+2}$,
$h_1\sim (5n+4)Ct^{n+1}/3$ and $h_0\sim Ct^{n+4}$.
Hence $h_0'+ah_1\sim 8(n+2)Ct^{n+3}/3$, again impossible.

\emph{Three integral parameters.} It remains to treat $\eta=(1,0,0)$.
In the symmetric chart $x=f_1$, $y=f_2$ the system is
\[
 x'=x(at+x+2y),\qquad y'=-y(at+2x+y),\qquad a=-2.
\]
Neither coordinate direction is invariant. For an invariant algebraic
slope $r=dy/dx$ on the time fibres, put $k=xr/y$. By \eqref{slope},
\[
 D(k)=-2x-(x+y)k-2yk^2 .
\]
Write $y=xw$ and expand $k$ in Puiseux powers of $x$ over
$\overline{\C(t,w)}$ at the generic point of the exceptional divisor.
We may assume nonnegative order. Indeed, $(x,y)\mapsto(-y,-x)$
preserves the displayed form of the system with $a$ replaced by $-a$
and sends $k$ to $1/k$.

Put $T=\partial_t-2atw\partial_w$. The constant coefficient satisfies
$Tk_0=0$, hence $k_0=\kappa\in\C$. To see this, a rational constant
of $T$ has Laurent coefficients in $w$ satisfying
$h_j'-2jat h_j=0$. For $j\ne0$ this forces $h_j=0$, since the logarithmic
derivative of a rational function tends to zero at infinity. For an
algebraic constant of $T$, all coefficients of its monic minimal polynomial
are rational constants of $T$ by differentiation.

Now $D(w)=-2atw-3xw(1+w)$. Since every term on the right of the
equation for $k$ is divisible by $x$ after substitution, the coefficient
$k_1$ of $x$, taken as zero if absent, satisfies
\[
 (T+at)k_1=-(2+\kappa)-(\kappa+2\kappa^2)w .
\]
Positive fractional powers below one cannot contribute at this order.
Take the normalized trace over $\C(t,w)$ by Lemma~\ref{lem:poles-conjugation}(1).
Its coefficients of $1,w$ at $w=0$ solve $h'\pm at h=C$ with the two
respective constants on the right. A rational solution is polynomial
by comparison of finite poles, and comparison of degrees then forces
$h=C=0$. This would require both $\kappa=-2$ and
$\kappa+2\kappa^2=0$, a contradiction. The chart is birational to the
scalar equation at the generic point, so Proposition~\ref{prop:equivtransfer}
concludes the proof.
\end{proof}

\subsection{Nonintegral symmetric parameters}
\begin{proposition}\label{prop:p4-primitive}
For every $(a_0,b_0)\in\C^2$, the equation $P_{\rm IV}(a_0,b_0)$
is transversally primitive.
\end{proposition}
\begin{proof}
Choose $\eta_1$ with $\eta_1^2=-b_0/2$ and set
$\eta_0=(1-\eta_1+a_0)/2$, $\eta_2=(1-\eta_1-a_0)/2$. If any $\eta_i$
is integral, Proposition~\ref{prop:p4-special} applies. Assume henceforth
that $\eta_0,\eta_1,\eta_2\notin\Z$. There may still be a rational solution,
as for $(1/3,1/3,1/3)$ \cite{Murata,NY}. We choose a branch with both
coordinates of order $O(t^{-1})$ in the chart $x=f_1$, $y=f_2$, where
\[
 x'=-2tx+x^2+2xy+2\eta_1,\qquad
 y'=2ty-2xy-y^2+2\eta_2.
\]
In the notation of Umemura and Watanabe \cite{UW}, take $q=-f_1$, $p=f_2$ and
$v_1+v_2+v_3=0$, with $\eta_1=v_2-v_1$, $\eta_2=v_1-v_3$ and
$\eta_0=1+v_3-v_2$. Their equations are
\[
 q'=q(2p-q-2t)-2\eta_1,\qquad p'=p(2q-p+2t)+2\eta_2.
\]
All three differences $v_i-v_j$ with $i<j$ are nonintegral, so the parameter
lies outside the set $W$ of \cite{UW}. The leading terms $-2tx$ and $2ty$
determine the coefficients of a unique formal solution with
\[
 x=\eta_1/t+O(t^{-2}),\qquad y=-\eta_2/t+O(t^{-2}).
\]
If algebraic, $f_1$ would be rational by Lemma~\ref{lem:algebraic-rational}(2), applied to
$u=-f_1$. Here $b_0=-2\eta_1^2\ne0$. At any finite pole, substitution in the scalar equation first
gives order one, then residue $\pm1$. In fact for $u\sim a/(t-t_0)$ the leading equation is
$2a=a/2+3a^3/2$. The finite residues of $f_1\,dt$ are integers, whereas its residue at infinity is
$-\eta_1$, contradicting the residue theorem. Hence $(q,p)$ is a
transcendental solution. Since the parameter lies outside $W$, neither
exceptional family in \cite[Theorem~3.2(i)--(ii)]{UW} occurs. By
\cite[Theorem~3.2(iii)]{UW} and Lemma~\ref{lem:analytic-transfer}(2), $q,p$
are algebraically independent over $\C(t)$, and so are $x,y$.

Translate to the formal solution. The linear matrix is
$\operatorname{diag}(-2t,2t)+O(t^{-1})$, and the quadratic parts are
$x^2+2xy$ and $-2xy-y^2$. There are no cubic terms. By
Lemma~\ref{lem:formal-diagonalization} with $r=1$ and $a=2$, the diagonalizing change is $I+O(t^{-2})$
and $\lambda\sim-2t$. In the resulting coordinates, $b_{11}=-2+O(t^{-2})$,
$b_{02}-a_{11}=-3+O(t^{-2})$, and $a_{02},b_{20}=O(t^{-2})$. The phase
divergence remains zero. The two coefficient equations in Theorem~\ref{prop:resonant} give
$v\sim1/t$ and $u=O(t^{-3})$ (here $u,v$ denote the coefficients in that theorem). Consequently
\[
 [t^{-1}]\mathcal R=-\tfrac12[t^{-1}]R_x=\frac32.
\]
Theorem~\ref{prop:resonant} excludes a flag in the symmetric chart.
Since $u=-x$ and $y=(x'+2tx-x^2-2\eta_1)/(2x)$ at the generic point,
Proposition~\ref{prop:equivtransfer} gives the assertion for the scalar equation.
\end{proof}

\section{The fifth equation}\label{sec:p5}
We use the normalization
\begin{equation}\label{eq:p5standard}
 u''=\left(\frac1{2u}+\frac1{u-1}\right)(u')^2-\frac{u'}t+
 \frac{(u-1)^2}{t^2}\left(\alpha u+\frac\beta u\right)
 +\frac{\gamma u}t+\frac{\delta u(u+1)}{u-1}.
\end{equation}
We denote this equation by $P_{\rm V}(\alpha,\beta,\gamma,\delta)$, where $(\alpha,\beta,\gamma,\delta)\in\C^4$.
\subsection{\texorpdfstring{The case $\delta=0$}{The case delta = 0}}\label{sec:p5-degenerate}
\begin{proposition}[Quadrature]\label{prop:p5-quadrature}
For every $\alpha,\beta\in\C$, the equation $P_{\rm V}(\alpha,\beta,0,0)$ admits a flag on its
phase space, given by the differential of the nonconstant rational first integral
\[
 J=\frac{t^2(u')^2}{u(u-1)^2}-2\alpha u+\frac{2\beta}{u}.
\]
\end{proposition}
\begin{proof}
By \eqref{eq:p5standard} with $\gamma=\delta=0$,
$D(t^2v^2/(u(u-1)^2))=2v(\alpha+\beta/u^2)$, so $D(J)=0$
(cf. \cite[32.9.12]{DLMF}). The coefficient of $v^2$ in $J$ is nonzero.
\end{proof}

\begin{proposition}[The degenerate case]\label{prop:p5-degenerate}
Let $\alpha,\beta\in\C$ and $\gamma\in\C^*$. Then
$P_{\rm V}(\alpha,\beta,\gamma,0)$ is transversally primitive.
More precisely, choose $a,b\in\C$ with $a^2=2\alpha$, $b^2=-2\beta$
and $\epsilon\in\{-1,1\}$. After the rescaling $t=(\epsilon/\gamma)\tau$,
the equation is related by a generically finite correspondence to
\[
 P_{\rm III}(2(a-b),2\epsilon(a+b+1),1,-1).
\]
\end{proposition}
\begin{proof}
The rescaling replaces $\gamma$ by $\epsilon$. Denote the new time by $t$.
We verify the correspondence of \cite[Lemma~2.1 and (2.2)--(2.9)]{ClarksonDeg}
at the generic point. Consider
\begin{align*}
 xq_x&=2q^2p-xq^2-(2a+2b+1)q+\epsilon x,\\
 xp_x&=-2qp^2+2xqp+(2a+2b+1)p-2bx.
\end{align*}
Eliminating $p$ in the first equation gives \eqref{eq:p3standard} for $q(x)$ with the stated
parameters (using $\epsilon^2=1$). Put $t=x^2/2$, $u=p/(p-x)$. Then
\[
 u_t=\frac{2(qp(p-x)-(a+b)p+bx)}{x(p-x)^2}.
\]
Differentiation with $x^{-1}\dd/\dd x$ gives exactly \eqref{eq:p5standard}, with parameters
$(a^2/2,-b^2/2,\epsilon,0)$. The inverse is given by $p=xu/(u-1)$ and
\[
 q=\frac{x(p-x)^2u_t/2+(a+b)p-bx}{p(p-x)},\qquad x^2=2t.
\]
After adjoining $x$ with $x^2=2t$, these formulas give a rational inverse
on the open set where $xp(p-x)\ne0$.
Proposition~\ref{prop:equivtransfer} identifies the flag problem with that
of $P_{\rm III}(2(a-b),2\epsilon(a+b+1),1,-1)$. Its third and fourth
parameters are both nonzero, so Proposition~\ref{prop:p3-primitive}
excludes a flag for every $a,b$.
\end{proof}

\subsection{The Whittaker locus}\label{sec:pv-whittaker}
We first work with $\delta=-1/2$. Put $a^2=2\alpha$, $b^2=-2\beta$.
By \cite[(4.3) of the preprint]{TOS}, the root parameters of
\eqref{eq:pv-general-ham} are
\begin{equation}\label{eq:pv-roots}
 r_1=a,\quad r_3=b,\quad r_0=(1-a-b+\gamma)/2,\quad r_2=(1-a-b-\gamma)/2.
\end{equation}
Write $r_i=w_i-w_{i+1}$ for $i=0,1,2$ and $r_3=1+w_3-w_0$. Only the differences
of the $w_i$ matter. By \cite[(4.4) of the preprint]{TOS} the first three simple
reflections interchange adjacent weights and the cyclic generator sends
$(w_0,w_1,w_2,w_3)$ to $(w_1,w_2,w_3,w_0-1)$. Thus the extended affine Weyl group allows
permutations and individual integer translations. Two weights are congruent modulo $\Z$ precisely
when a proper cyclic interval of the roots has integral sum. It suffices to use intervals of length
one or two, by taking complements. Substitution from \eqref{eq:pv-roots} gives the conditions in the
following proposition \cite[32.10.23--24]{DLMF}.

\begin{proposition}[The Whittaker locus]\label{prop:p5-special}
The equation $P_{\rm V}(a^2/2,-b^2/2,\gamma,-1/2)$, with $a,b,\gamma\in\C$, is transversally
primitive on the classical Whittaker-solution locus, namely whenever $a\in\Z$, or $b\in\Z$, or
\[
 \epsilon_1 a+\epsilon_2 b+\epsilon_3\gamma\in 2\Z+1
 \quad\text{for some }\epsilon_1,\epsilon_2,\epsilon_3\in\{-1,1\}.
\]
\end{proposition}
We organize the proof by the size of a largest congruence class of weights.

\begin{lemma}[Classes of size two]\label{lem:pv-two}
For every $a,b\in\C\setminus\Z$, the equation
\[
 P_{\rm V}(a^2/2,-b^2/2,1-a-b,-1/2)
\]
with root parameters $(1-a-b,a,0,b)$ is transversally primitive. The same holds for its birational
B\"acklund transforms and nonzero constant time rescalings.
\end{lemma}
\begin{proof}
Specializing \eqref{eq:pv-general-ham} in coordinates $(Q,P)$ to root parameters $(1-a-b,a,0,b)$ gives
\[
 t\mathcal H=P(P+t)Q(Q-1)-bPQ-aP(Q-1).
\]
The scalar dependent variable is $q=1-1/Q$. The time-preserving canonical change $p=PQ^2$ yields the Hamiltonian
\[
 \mathcal H=R(t,q)p+\frac{q(q-1)^2}{t}p^2,
 \qquad R(t,q)=\frac{aq^2+(b-a+t)q-b}{t}.
\]
Indeed $dP\wedge dQ=dp\wedge dq$ on a time fibre, and $P(Q-1)=(p/Q^2)(Q-1)=p q(1-q)$. Its equations
give the scalar fifth equation at the parameters of the statement. In particular $p=0$ is invariant
and carries the classical Riccati equation of Whittaker type (cf. \cite[32.10.25]{DLMF}). The
coefficient of $p$ in the first equation is
\[
 S=\frac{2q(q-1)^2}{t}.
\]

Suppose that the restricted equation has an algebraic solution. In $tq'=aq^2+(b-a+t)q-b$ we have
$ab\ne0$. A growing branch at infinity must have leading term $-t/a$, by balance of $aq^2$ and
$tq$. A bounded branch must tend to zero with leading term $b/t$. Thus $(2aq+b-a+t)/t$ tends to
$-1$ or $1$. By Lemma~\ref{lem:riccati-infty} the solution is rational. In the growing case
substitution of $q=-t/a+C+O(t^{-1})$ gives $C=(1+a-b)/a$.

At $0$ a rational solution cannot have a pole, by the quadratic term. Its value must be either $1$
or $-b/a$. At a finite nonzero pole $t_j$ the pole is simple and its residue is $-t_j/a$. Apply the
residue theorem to $q(t)\,dt/t$. If $N$ is the number of nonzero poles, the sum of its finite
residues is $q(0)-N/a$. For the bounded branch, $q(t)/t=O(t^{-2})$,
so $q(0)-N/a=0$. This gives $a=N$ or $b=-N$. For the growing branch,
$q(t)/t=-1/a+C/t+O(t^{-2})$, so $q(0)-N/a=C$. This gives $b=N+1$ or
$a=-N-1$. Both cases contradict $a,b\notin\Z$.

Corollary~\ref{prop:ham-riccati} now implies that a flag would give a polynomial $H=\sum_{j=0}^4h_j(t)q^j$ satisfying
\[
 tH_t+(aq^2+(b-a+t)q-b)H_q-2(2aq+b-a+t)H
 =2q(q-1)^2.
\]
With $h_{-1}=h_5=0$, its coefficient equations are
\[
 th_j'+(j-2)(b-a+t)h_j+a(j-5)h_{j-1}-b(j+1)h_{j+1}=c_j,
\]
where $(c_0,c_1,c_2,c_3,c_4)=(0,2,-4,2,0)$. Set $M=\max_j\deg_t h_j$, the maximum of the degrees at
infinity of the nonzero rational coefficients. If $M>0$, only $h_2$ can have degree $M$, since
for $j\ne2$ a term of degree $M+1$ could not be cancelled. In the equation at $j=2$, the leading term of
$th_2'$ then has degree $M$ and is nonzero, while the other terms have smaller degree. This is
impossible. If $M=0$, the same comparison gives $h_j=O(t^{-1})$ for $j\ne2$, and $th_2'=O(t^{-1})$.
The equation at $j=2$ then has left side $O(t^{-1})$ and right side $-4$. If $M<0$ the same
contradiction is immediate. The zero polynomial is not a solution either. The argument requires no
information about the coefficient functions at finite times. Thus no flag exists on this locus.
Proposition~\ref{prop:equivtransfer} gives the same conclusion after the stated transformations.
\end{proof}

\begin{lemma}[Integral roots]\label{lem:pv-integral}
Let $(r_0,r_1,r_2,r_3)\in\Z^4$ have sum one. Then
$P_{\rm V}(r_1^2/2,-r_3^2/2,r_0-r_2,-1/2)$ is transversally primitive.
In particular, this holds for $P_{\rm V}(0,0,1,-1/2)$.
\end{lemma}
\begin{proof}
For the root parameters $(1,0,0,0)$ the Hamiltonian in \eqref{eq:pv-general-ham} is
\[
 \mathcal H=q(q-1)(p+p^2/t).
\]
Proposition~\ref{prop:split-riccati} applies with $R=q(q-1)$, $\chi=1/t$. The variable $u=1-1/q$
gives $(0,0,1,-1/2)$. If all $r_i$ are integral, the differences $w_i-w_j$
are integers. The translations generated by \cite[(4.4) of the preprint]{TOS}
can therefore arrange $w_1=w_2=w_3=w_0-1$, giving $(1,0,0,0)$.
Proposition~\ref{prop:equivtransfer} gives the result for the original roots.
\end{proof}

For a class of three congruent weights the restricted equation is linear. Its inhomogeneous term
gives a different pole obstruction.

\begin{proposition}\label{prop:pv-linear}
For every $b\in\C\setminus\Z$, the equation $P_{\rm V}(0,-b^2/2,1-b,-1/2)$, with root parameters
$(1-b,0,0,b)$, is transversally primitive.
\end{proposition}
\begin{proof}
In the Hamiltonian coordinates $(Q,P)$ of \eqref{eq:pv-general-ham}, its Hamiltonian is
\[
 \mathcal H=Q(Q-1)(P+P^2/t)-bQP/t.
\]
The canonical change $x=1/Q$, $p=-Q^2P$ yields $\mathcal H=R(t,x)p+K(t,x)p^2$, where
\[
 c(t)=1+b/t,\qquad R=c(t)x-1,\qquad K=x^2(1-x)/t.
\]
Thus $F=R+2Kp$, $G=-cp-K_xp^2$ are the two components of the normalized field. The hypersurface
$p=0$ is invariant and the restricted equation is the linear equation $x'=cx-1$. Write
$D_R=\partial_t+(cx-1)\partial_x$.

First, $x'=cx-1$ has no algebraic solution in its affine chart. The normalized trace of such a
solution would be rational by Lemma~\ref{lem:poles-conjugation}(1). Differentiation excludes poles away from zero, and a pole of order
$m>0$ at zero would require $b=-m$. A rational solution would thus be polynomial. At infinity it
must be the constant $1$, and substitution would then give $b=0$.

It follows from Lemma~\ref{lem:poles-conjugation}(1)--(2) that the normalized trace of an algebraic
solution of $(D_R+B(t))U=A(t,x)$, for $A\in\C(t)[x]$, $B\in\C(t)$, belongs to $\C(t)[x]$. Moreover $D_R
h=\kappa c h$, $\kappa\in\Q^*$, has no nonzero algebraic solution. Its norm would belong to
$\C(t)^*$ by Lemma~\ref{lem:poles-conjugation}(1)--(2) and have logarithmic derivative $n\kappa c$, whose limit at infinity is
$n\kappa\ne0$.

Finally, for a nonzero constant $C$ the equation
\begin{equation}\label{eq:pv-linear-pole}
 h'+(1+b/t)h=C/t
\end{equation}
has no rational solution. As above it has no poles at finite nonzero times, and a pole of order
$m>0$ at zero would require $b=m$. Hence a rational solution is polynomial, but a nonzero polynomial
cannot satisfy the displayed equation by comparison at infinity. We will also use that the
homogeneous equation $h'+j c(t)h=0$ has no nonzero rational solution if $j$ is a nonzero integer,
by the logarithmic derivative at infinity.

By Proposition~\ref{thm:A} a flag would give an invariant vertical line algebraic over $\C(t,x,p)$. The two coordinate
directions are excluded since $F_p=2K\ne0$ and $G_x=-K_{xx}p^2\ne0$. Write it as
$\partial_x+r\partial_p$ with nonzero algebraic $r$. As in the proof of
Proposition~\ref{prop:split-riccati}, orders and algebraic coefficients along $p=0$ can be compared
in a classical Puiseux expansion over the algebraic closure of $\C(t,x)$. Let $\lambda$ be the
initial exponent. If $\lambda\le0$, then $H=1/r$ is regular in this expansion and its initial
reduction satisfies
\[
 (D_R-2c)H_0=2K=2x^2(1-x)/t.
\]
By Lemma~\ref{lem:poles-conjugation}(1)--(2) the normalized trace of $H_0$ is
a solution in $\C(t)[x]$. Its degree is at most three, since a leading term of degree $j>3$ would require
$h_j'+(j-2)c h_j=0$. Since the right side has degree three, the cubic coefficient must satisfy
$h_3'+c h_3=-2/t$, contradicting \eqref{eq:pv-linear-pole}.

If $\lambda>0$, the projective equation \eqref{slope} is
\[
 D(r)=-K_{xx}p^2+(-2c-4K_xp)r-2Kr^2.
\]
If $0<\lambda<2$, the first coefficient $h\ne0$ satisfies $D_Rh=(\lambda-2)c h$, excluded by the
norm argument. If $\lambda>2$, the nonzero term $-K_{xx}p^2$ cannot be cancelled. Finally if
$\lambda=2$, the first coefficient satisfies
\[
 D_R h=-K_{xx}=(6x-2)/t.
\]
Its normalized trace would be polynomial in $x$, by Lemma~\ref{lem:poles-conjugation}(1)--(2). The degree is at most one
because a leading term of degree $j>1$ would require $h_j'+jc h_j=0$. The coefficient of $x$ must
then solve $h_1'+ch_1=6/t$, contradicting \eqref{eq:pv-linear-pole}. All possible orders are
excluded, proving the proposition.
\end{proof}

\begin{proof}[Proof of Proposition~\ref{prop:p5-special}]
By \eqref{eq:pv-roots}, the hypotheses imply that two weights are congruent
modulo $\Z$. The action in \cite[(4.4) of the preprint]{TOS} permits arbitrary
permutations and integer shifts of the weights. If a largest congruence class has two elements, permute and translate the weights so that $w_2=w_3$
and $w_0,w_1$ lie outside the class. Then $r_2=0$ and $r_1,r_3\notin\Z$. Lemma~\ref{lem:pv-two}
covers both partitions $2+1+1$ and $2+2$.

For a class of size three, take $w_1=w_2=w_3$ with $w_0$ outside. Then $r_1=r_2=0$ and
$r_3\notin\Z$, so Proposition~\ref{prop:pv-linear} applies. If all four weights are congruent, all
roots are integral and Lemma~\ref{lem:pv-integral} applies. Proposition~\ref{prop:equivtransfer}
transports each conclusion to the full orbit.
\end{proof}

\subsection{Pairwise incongruent weights}
\begin{proposition}\label{prop:p5-nondegenerate}
For every $\alpha,\beta,\gamma\in\C$ and $\delta\in\C^*$, the equation
$P_{\rm V}(\alpha,\beta,\gamma,\delta)$ is transversally primitive.
\end{proposition}
\begin{proof}
Choose $c\in\C^*$ with $c^2\delta=-1/2$. In \eqref{eq:p5standard} the change
$t=c\tau$ replaces $(\gamma,\delta)$ by $(c\gamma,-1/2)$ and preserves
primitivity by Proposition~\ref{prop:equivtransfer}. Write $\gamma$ for the
new third parameter and choose $a^2=2\alpha$, $b^2=-2\beta$.

If $a\in\Z$ or $b\in\Z$, or if some signed sum $\pm a\pm b\pm\gamma$ is an odd
integer, Proposition~\ref{prop:p5-special} applies. Otherwise the weights
defined by \eqref{eq:pv-roots} and the relations $r_i=w_i-w_{i+1}$
for $0\le i\le2$, $r_3=1+w_3-w_0$, are pairwise incongruent modulo $\Z$.
Indeed, up to sign and addition of integers the six pairwise differences
are $r_1,r_3,r_0,r_2,r_0+r_1,r_1+r_2$. Integrality of either of the first
two requires $a$ or $b$ integral. For any of the last four it requires
an odd signed sum.

To apply \cite[Theorem~1.2]{WatanabeV}, put
$(v_1,v_2,v_3,v_4)=(w_2,w_1,w_3,w_0-1)$ up to the common shift making
$\sum v_i=0$. Then
\[
 r_1=v_2-v_1,\quad r_3=v_3-v_4,\quad r_2=v_1-v_3,\quad r_0=1+v_4-v_2.
\]
In these coordinates \eqref{eq:pv-general-ham} gives Watanabe's polynomial equations
\[
 \begin{aligned}
 tq'&=q(q-1)(2p+t)-(r_1+r_3)q+r_1,\\
 tp'&=-(2q-1)p(p+t)+(r_1+r_3)p-r_2t.
 \end{aligned}
\]
Watanabe's scalar variable is $U=q/(q-1)$, so $u=1/U$ \cite[p.~232]{WatanabeV}.
Inversion sends $(\alpha,\beta,\gamma,\delta)$ to
$(-\beta,-\alpha,-\gamma,\delta)$. Since $\sum_i v_i=0$, we have
$r_0-r_2=1-2(v_1+v_2)$, giving our parameters
$(r_1^2/2,-r_3^2/2,r_0-r_2,-1/2)$. All six differences $v_i-v_j$ with
$i<j$ are nonintegral. Thus the parameter lies outside Watanabe's set $W$.

To find the formal solution, write $\mathcal H_{\rm V}=H^{(0)}+t^{-1}H^{(1)}$, where
\[
 H^{(0)}=q(q-1)p+r_2q,\qquad
 H^{(1)}=q(q-1)p^2-(r_1+r_3)qp+r_1p.
\]
The rational canonical change
\[
 q=\frac{x}{1+x},\qquad p=(1+x)^2y+r_2(1+x)
\]
has determinant one and transforms $H^{(0)}$ exactly to $-xy$. The transformed $H^{(1)}$ is the polynomial
\[
 ((1+x)y+r_2)(-x(1+x)y-xr_2-xr_3+r_1).
\]
The coefficient of $x^2y^2$ in this polynomial is $-2$. There exists a unique formal solution
$(x,y)=O(t^{-1})$, by coefficient recursion using the invertible linear part $(-x,y)$. In the
original chart $q=r_1/t+O(t^{-2})$, $p=r_2+O(t^{-1})$.

Outside the Whittaker locus $r_1,r_3\notin\Z$, in particular $r_1\ne0$. The corresponding scalar
formal solution is $u=1-1/q=-t/r_1+O(1)$. If algebraic, it is rational in $t$, by
Lemma~\ref{lem:algebraic-rational}(1), since $\alpha\beta\ne0$. At a nonzero finite point with
$u=1$, comparison of the terms $u'^2/(u-1)$ and $\delta u(u+1)/(u-1)$ forces a simple zero of $u-1$
and $u'=\pm1$. At a nonzero finite zero of $u$, comparison of the terms $u'^2/(2u)$ and
$\beta(u-1)^2/(t^2u)$ forces a simple zero and $u'=\pm r_3/t$. Here $\delta=-1/2$ and
$\beta=-r_3^2/2\ne0$.

If $u(0)\ne1$, including a pole at zero, the form $dt/(u-1)$ is regular there. At all other finite
poles its residues are $\pm1$, and at infinity its residue is $r_1$. Thus $r_1\in\Z$. If $u(0)=1$,
use $dt/(tu)$. Its residue at zero is $1$, at each nonzero finite pole it is $\pm1/r_3$, and at
infinity it vanishes. Hence $r_3\in\Z$. Each conclusion contradicts the parameter condition. The
chosen formal solution is therefore transcendental. The exceptional families
in \cite[Theorem~1.2(i)--(iii)]{WatanabeV} all have parameters in $W$.
Consequently \cite[Theorem~1.2(iv)]{WatanabeV} and
Lemma~\ref{lem:analytic-transfer}(2) give transcendence degree two for $(q,p)$
over $\C(t)$. Since $q=O(t^{-1})$, the inverse canonical change is defined
at the formal solution and $x,y$ are also algebraically independent.
For the other loci admitting rational solutions see \cite{ClarksonDunning,KLM}.

Translate to this solution and diagonalize by Lemma~\ref{lem:formal-diagonalization} with $r=0$ and $a=1$.
The linear change is $I+O(t^{-1})$, with determinant one and $\lambda\sim-1$.
The quadratic coefficients of the phase components are $O(t^{-1})$. In the
second component, the term $-2x^2y^2$ of $H^{(1)}$ contributes
$4xy^2/t$ through $-t^{-1}\partial_xH^{(1)}$. Translation by $O(t^{-1})$
and the last linear change affect this coefficient only by $O(t^{-2})$,
so $b_{12}=4/t+O(t^{-2})$.
The divergence is zero, and the equations for $u,v$ in Theorem~\ref{prop:resonant} give $u,v=O(t^{-1})$.
Thus
\[
 [t^{-1}]\mathcal R=-\tfrac12[t^{-1}]b_{12}=-2.
\]
This contradicts \eqref{eq:resonance-final} if a flag exists.
Theorem~\ref{prop:resonant} thus excludes a flag in the Hamiltonian
coordinates, and Proposition~\ref{prop:equivtransfer} gives the conclusion
for the scalar equation via $u=1-1/q$.
\end{proof}

\section{The sixth equation and the proof of the Main Theorem}\label{sec:p6}
We use the scalar normalization of \cite[32.2.6]{DLMF}.
\begin{proposition}\label{prop:p6-primitive}
For every $(\alpha,\beta,\gamma,\delta)\in\C^4$, the equation
$P_{\rm VI}(\alpha,\beta,\gamma,\delta)$ is transversally primitive.
\end{proposition}
\begin{proof}
Suppose that a flag exists on a finite algebraic cover. Intersecting its tangent
plane with $\ker dt$ gives an algebraic invariant direction by
Proposition~\ref{thm:A}. Normalize its conormal on the time fibres to
$dv+a\,du$ and let $a_1,\ldots,a_d$ be the distinct conjugates of $a$.
The symmetric product
\[
 \prod_{j=1}^d(dv+a_j\,du)
\]
has rational coefficients and generically distinct factors. On a general
time fibre of the space of initial conditions it defines a singular web,
obtained in each chart by clearing denominators and removing common factors.

Where the directions are regular and distinct, the bracket condition in
Proposition~\ref{thm:A} implies that the flow transports them as a set.
The resulting equality of projective classes of symmetric forms extends
meromorphically across the discriminant on overlaps of flow charts.
Consequently holonomy preserves the web, even when individual directions
cannot be followed along an entire loop.

Over the smooth locus of the character cubic, the Riemann--Hilbert
correspondence is an analytic isomorphism. It identifies the monodromy
action with that of $\Gamma_2$ \cite[p.~2970]{CL}. The resulting web
is analytic and $\Gamma_2$-invariant. Since $\Gamma_2$ has finite index
in $\Gamma_2^\pm$ \cite[p.~2931]{CL}, taking the reduced union of the
finitely many translates also gives a $\Gamma_2^\pm$-invariant web.
Cantat and Loray exclude such webs in \cite[Proposition~5.3]{CL}.
In the proof of \cite[Theorem~6.1, p.~2973]{CL}, they explain why the
argument applies directly to $\Gamma_2$-invariant analytic webs, including
on the Cayley cubic. This contradiction proves the assertion.
\end{proof}

\Needspace{10\baselineskip}
\begin{proof}[Proof of the Main Theorem]
Suppose $D$ is transversally imprimitive. By Definition~\ref{def:imprimitivity}
there is a flag on a finite algebraic cover. Propositions~\ref{prop:p1-primitive},
\ref{prop:p2-primitive}, \ref{prop:p4-primitive} and~\ref{prop:p6-primitive}
exclude $P_{\rm I}$, $P_{\rm II}$, $P_{\rm IV}$ and $P_{\rm VI}$, respectively.

For $P_{\rm III}$, Proposition~\ref{prop:p3-primitive} forces
$(\alpha,\gamma)=(0,0)$ or $(\beta,\delta)=(0,0)$.
Proposition~\ref{prop:p3-quadrature} gives a nonconstant rational first
integral in either case. For $P_{\rm V}$, Proposition~\ref{prop:p5-nondegenerate}
first forces $\delta=0$. Proposition~\ref{prop:p5-degenerate} then forces
$\gamma=0$, and Proposition~\ref{prop:p5-quadrature} gives a nonconstant
rational first integral.

Conversely, if $I\in\C(t,u,v)\setminus\C$ satisfies $D(I)=0$, then
$dI\ne0$, $dI(D)=0$ and $dI\wedge d(dI)=0$. Thus $dI$ satisfies
\eqref{eq:imprimitivity} on the identity cover. This proves the equivalence
and the asserted list of parameters.
\end{proof}

\bigskip
\noindent{\sffamily\bfseries AI disclosure}\enspace
The mathematical ideas, results and proofs presented in this paper were
conceived and developed by the authors. ChatGPT (OpenAI) was used as an
auxiliary tool to assist in checking calculations, examining mathematical
arguments, and drafting and revising the exposition. The authors take full
responsibility for the mathematical correctness and content of the paper.

\end{document}